\documentclass[11pt, a4paper]{article}

\usepackage[a4paper, top=2.5cm, bottom=2.5cm, left=2.2cm, right=2.2cm]{geometry}
\usepackage[utf8]{inputenc}
\usepackage[T1]{fontenc}
\usepackage{amsmath,amssymb,amsthm,mathtools}
\usepackage{etoolbox}
\usepackage{graphicx}
\usepackage[title,titletoc]{appendix}
\AtBeginEnvironment{bmatrix}{\setlength{\arraycolsep}{6pt}\renewcommand{\arraystretch}{1.3}}
\usepackage[colorlinks=true,linkcolor=black,citecolor=black,urlcolor=black]{hyperref}

\newtheorem{theorem}{Theorem}[section]
\newtheorem{proposition}[theorem]{Proposition}
\newtheorem{lemma}[theorem]{Lemma}
\newtheorem{corollary}[theorem]{Corollary}
\theoremstyle{definition}
\newtheorem{definition}[theorem]{Definition}
\newtheorem{remark}[theorem]{Remark}
\newtheorem{example}[theorem]{Example}
\numberwithin{equation}{section}

\title{Neutral coatings for inclusions of general shape}
\author{Doosung Choi\thanks{Department of Mathematics, Applied Mathematics, and Statistics, Case Western Reserve University, Cleveland, OH 44106, USA (\texttt{doosung.choi@case.edu}).}}
\date{}

\begin{document}
\maketitle

\begin{abstract}
We consider the conductivity problem with a multi-coated inclusion in two dimensions, where the core is of general shape and the coating interfaces are arbitrary analytic curves. The field perturbation due to the inclusion admits the geometric multipole expansion whose coefficients are the Faber polynomial polarization tensors (FPTs). We derive a matrix expression for the FPTs in terms of the conductivities and the exterior conformal mappings of the interfaces, and a coupled formulation that is uniquely solvable for every multi-coated inclusion and whose finite sections converge geometrically. We also prove that every core with analytic boundary and positive conductivity admits double coatings neutral up to any prescribed order $N$ when the coatings are sufficiently large, and numerically construct multi-coated inclusions of general shape for which the FPTs corresponding to uniform fields vanish up to high order, so that they perturb all uniform fields much less than the uncoated cores.
\end{abstract}




\section{Introduction}

We consider the field perturbation due to a multi-coated inclusion in a homogeneous background in two dimensions. The perturbation admits the multipole expansion whose coefficients are the generalized polarization tensors (GPTs) \cite{Ammari:2013:MSM,Ammari:2007:PMT}. Inclusions that do not perturb uniform fields are called neutral inclusions \cite{Ammari:2013:ENCa,Milton:2002:TC}.

Coated disks and spheres with suitable conductivities are neutral to all uniform fields \cite{Hashin:1962:EMH,Hashin:1962:VAM}. Nonelliptical coated inclusions can be neutral to a single uniform field \cite{Jarczyk:2012:NCI,Milton:2001:NCI}, whereas a coated inclusion neutral to two linearly independent uniform fields consists of confocal ellipses, and of concentric disks if the background is isotropic \cite{Kang:2014:CIF} (see \cite{Ji:2026:CCE} for higher dimensions). Neutrality can also be achieved by imperfect interfaces \cite{Benveniste:1999:NIC,Torquato:1995:EIP} and, for nonelliptical shapes, by anisotropic coatings \cite{Lim:2020:IGS}. With isotropic phases and perfect interfaces, Wang and Schiavone \cite{Wang:2022:MEI} obtained multi-coated inclusions neutral to all uniform fields whose interfaces are images of concentric circles under a common polynomial mapping with as many non-constant terms as coating layers. A prescribed core is attained there only if it is the image of a disk under a polynomial univalent on a larger disk, which excludes, for instance, ellipses.

A weaker notion is that of GPT-vanishing structures, whose leading-order GPTs vanish so that they are neutral in the asymptotic sense. They were introduced in \cite{Ammari:2013:ENCa} to enhance near-cloaking and exist for multi-coated concentric disks and balls with arbitrary radii \cite{Sun:2026:EUG}. Structures of general shape have been obtained by numerical shape optimization \cite{Feng:2017:CGV} and with imperfect interfaces \cite{Cho:2026:CMP,Choi:2024:CIV,Kang:2019:CWN}. If only the first-order GPT vanishes, the inclusion is called weakly neutral, and a core that is a small perturbation of a disk or a ball can be made weakly neutral by one coating \cite{Kang:2020:ECI,Kang:2021:PTV}. Recently, Deng, Liu, and Tao \cite{Deng:2026:EHO} proved the existence of noncircular multilayers whose GPTs vanish up to a prescribed order. They show that, for interfaces with threefold or higher rotational symmetry, one coating suffices for weak neutrality. If the symmetry is sufficiently high, all GPTs up to a given order can be canceled by coatings whose number equals the order when the core is small, its conductivity is close to that of the background, or the interfaces are close to concentric circles. Without symmetry, the interfaces and the conductivities are varied simultaneously near concentric circles, so that the core is a small perturbation of a disk. If the inner coating is perfectly insulating, the core has no influence on the exterior field, and any core can be hidden by a circular bilayer \cite{Han:2014:EDB}. To our knowledge, however, there has been no existence result for isotropic coatings of positive and finite conductivity that cancel the field perturbation for all uniform fields up to arbitrary order around a prescribed core of general shape.

In our previous work \cite{Choi:2023:GME}, we proposed the geometric multipole expansion, whose coefficients are the Faber polynomial polarization tensors (FPTs), and expressed the FPTs in terms of the Grunsky coefficients (see also \cite{Choi:2021:ASR,Jung:2021:SEL}, and \cite{Choi:2026:FWF} for multiple inclusions). There, the coating interfaces were level curves of the exterior conformal mapping of the core, so that only the conductivities could be tuned and only one of the two groups of FPTs could be made to vanish. The expression in \cite{Choi:2023:GME} was also used for the computer-assisted proofs in \cite{Deng:2026:EHO}.

In this paper, we consider multi-coated inclusions whose coating interfaces are arbitrary analytic curves. We derive a transfer-matrix expression for the FPTs, which reduces to that in \cite{Choi:2023:GME} for level-curve coatings and, like it, requires the invertibility of infinite matrices. We then derive a second formulation that couples the unknowns on all interfaces, and we prove that it is uniquely solvable for every multi-coated inclusion and that its finite sections converge geometrically.

We then turn to neutrality. The core is prescribed, of general shape and of arbitrary positive conductivity, and the shapes and conductivities of the coatings are the unknowns. We prove by the implicit function theorem that two coatings suffice for neutrality to all uniform fields up to any prescribed order when the coatings are large compared with the core. We also show that a convergent sequence of inclusions neutral up to increasing orders has an exactly neutral limit. For coatings of moderate size, which the existence theorem does not cover, we numerically construct double-coated inclusions for an elliptical core and a car-shaped core without symmetry, and a triple-coated inclusion for a kite-shaped core, all neutral up to the sixteenth order.

The paper is organized as follows. In Section~\ref{sec:pre}, we review the Faber polynomials and define the FPTs of a multi-coated inclusion. Section~\ref{sec:fpt} is devoted to the transfer-matrix expression for the FPTs and the well-posed formulation. In Section~\ref{sec:neutral}, we present the limit theorem, the existence theorem, and the numerical construction of neutral inclusions. Section~\ref{sec:conclusion} contains concluding remarks. The coefficient bounds for Section~\ref{sec:fpt}, the numerical methods, and the proof of the existence theorem are given in Appendices~\ref{sec:bounds},~\ref{app:num}, and~\ref{app:exist}, respectively.

\section{Preliminaries}
\label{sec:pre}

\subsection{Faber polynomials and Grunsky coefficients}

Let $\Gamma \subset \mathbb{C}$ be an analytic Jordan curve. There uniquely exist $\gamma > 0$ and a conformal map
\[
\Psi : \{|w| > \gamma\} \to \mathbb{C} \setminus \overline{\mathrm{int}(\Gamma)}, \qquad
\Psi(w) = w + a_0 + \sum_{k=1}^{\infty} a_k w^{-k},
\]
which extends conformally to $\{|w| > \gamma - \kappa\}$ for some $\kappa > 0$. Let $\Phi = \Psi^{-1}$. The Faber polynomials $F_m$ and Grunsky coefficients $c_{mn}$ of $\Gamma$ are defined by
\begin{equation}\label{eq:faber}
\frac{w\Psi'(w)}{\Psi(w) - z} = \sum_{m=0}^{\infty} \frac{F_m(z)}{w^m}, \qquad
F_m(\Psi(w)) = w^m + \sum_{n=1}^{\infty} c_{mn} w^{-n},
\end{equation}
where $F_0 = 1$, $F_1(z) = z - a_0$, and $c_{1n} = a_n$ \cite{Choi:2023:GME,Duren:1983:UF,Pommerenke:1975:UF}. We set
\[
C = (c_{mn})_{m,n \ge 1}, \qquad
\gamma^{s\mathbb{N}} = \big(\gamma^{sn}\delta_{mn}\big)_{m,n \ge 1} \quad (s \in \mathbb{R}), \qquad
\mathbb{N} = \big(n\,\delta_{mn}\big)_{m,n \ge 1},
\]
where $\delta_{mn}$ is the Kronecker delta.

For a real-analytic function $f$ on $\Gamma$, we write
\[
f(\Psi(w)) = \sum_{k \in \mathbb{Z}} \hat{f}_k w^k \quad (|w| = \gamma), \qquad
f^+ = (\hat{f}_k)_{k \ge 1}, \qquad f^- = (\hat{f}_{-k})_{k \ge 1}.
\]
Since $\overline{w} = \gamma^2 / w$ on $|w| = \gamma$, conjugation acts by
\begin{equation}\label{eq:conj}
(\overline{f})^+ = \gamma^{-2\mathbb{N}}\,\overline{f^-}, \qquad (\overline{f})^- = \gamma^{2\mathbb{N}}\,\overline{f^+}.
\end{equation}

The following decomposition is a consequence of the convergence of Faber series \cite{Suetin:1998:SFP}.

\begin{lemma}\label{lem:faber}
Let $f$ be real-analytic on $\Gamma$. Then $f = P + E$ on $\Gamma$ with
\[
P(z) = \sum_{k \ge 0} \hat{f}_k F_k(z), \qquad
E(\Psi(w)) = \sum_{n \ge 1} \Big(\hat{f}_{-n} - \sum_{k \ge 1} c_{kn}\hat{f}_k\Big) w^{-n},
\]
where $P$ is holomorphic near $\overline{\mathrm{int}(\Gamma)}$ and $E \circ \Psi$ is holomorphic in $|w| > \gamma - \kappa'$ for some $\kappa' > 0$. In particular,
\[
f \ \text{extends holomorphically to } \mathrm{int}(\Gamma) \text{ and continuously to } \overline{\mathrm{int}(\Gamma)} \iff \hat{f}_{-n} = \sum_{k \ge 1} c_{kn}\hat{f}_k \quad \forall\, n \ge 1.
\]
\end{lemma}

\begin{proof}
Since $f \circ \Psi$ is holomorphic near $\{|w| = \gamma\}$, we have $\limsup_{k \to \infty}|\hat{f}_k|^{1/k} < \gamma^{-1}$, and the Faber series $P$ converges uniformly in a neighborhood of $\overline{\mathrm{int}(\Gamma)}$ \cite{Suetin:1998:SFP}. The Laurent coefficients of $P \circ \Psi$ can thus be computed termwise from~\eqref{eq:faber},
\[
P(\Psi(w)) = \sum_{k \ge 0}\hat{f}_k w^k + \sum_{n \ge 1}\Big(\sum_{k \ge 1} c_{kn}\hat{f}_k\Big) w^{-n},
\]
so that $f - P = E$ near $\Gamma$. If $f = g$ on $\Gamma$ with $g$ holomorphic in $\mathrm{int}(\Gamma)$ and continuous up to $\Gamma$, then the function equal to $g - P$ inside $\Gamma$ and to $E$ outside $\Gamma$ is continuous across $\Gamma$, hence entire by Morera's theorem, and it vanishes at $\infty$. Thus $E = 0$. Conversely, if $E = 0$, then $f = P$ on $\Gamma$.
\end{proof}

\subsection{FPTs of a multi-coated inclusion}

\begin{figure}[htbp]
\centering
\includegraphics[width=0.30\textwidth]{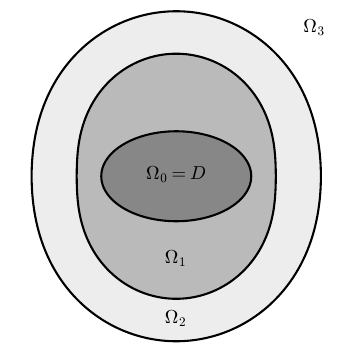}
\caption{A double-coated inclusion with the core $\Psi(w) = w + 0.25\,w^{-1}$, $\sigma_0 = 5$, satisfying~\eqref{eq:orderN_fpt} with $N=16$ and $\gamma_2 = 2.6$.}
\label{fig:geometry}
\end{figure}

Let $\Omega$ consist of a simply connected core $D = \Omega_0$ surrounded by $L$ homogeneous isotropic layers $\Omega_1, \dots, \Omega_L$ in an infinite background $\Omega_{L+1}$ (Fig.~\ref{fig:geometry}), with nested analytic Jordan interfaces $\Gamma_0 = \partial D \Subset \Gamma_1 \Subset \cdots \Subset \Gamma_L$. The conductivity and contrast parameters are
\[
\sigma = \sum_{j=0}^{L+1} \sigma_j\,\chi(\Omega_j) \quad (\sigma_{L+1} = 1,\ \sigma_j > 0,\ \sigma_j \neq \sigma_{j+1}), \qquad
\lambda_j = \frac{\sigma_j + \sigma_{j+1}}{2(\sigma_j - \sigma_{j+1})}, \quad j = 0, \dots, L.
\]
For each $j = 0, \dots, L$, let $\Psi_j, \Phi_j, \gamma_j, F_m^j, C_j$ denote the above quantities for $\Gamma_j$ (dropping the index for $j=0$), and set $\rho_L = \max_{z \in \Gamma_L} |\Phi(z)|$.

Identifying $x = (x_1, x_2) \in \mathbb{R}^2$ with $z = x_1 + i x_2 \in \mathbb{C}$, for $m \ge 1$ and $\alpha_m \in \mathbb{C}$ we consider
\begin{equation}\label{eq:trans}
\begin{cases}
\nabla \cdot (\sigma \nabla u) = 0 & \text{in } \mathbb{R}^2, \\
u(z) - H(z) = O(|z|^{-1}) & \text{as } |z| \to \infty,
\end{cases}
\qquad H(z) = 2\,\mathrm{Re}\big[\alpha_m F_m(z)\big].
\end{equation}
Then $u|_{\Omega_j} \in C^{1,\mu}(\overline{\Omega}_j)$ for some $\mu \in (0,1)$ \cite{Li:2000:GES}, and we call a holomorphic function in $\Omega_j$ \emph{regular} if it lies in $C^{1,\mu}(\overline{\Omega}_j)$. Since
\[
\int_{\Gamma_L} \partial_\nu (u - H)\big|_+\,ds = \sigma_0 \int_{\partial D} \partial_\nu u\big|_-\,ds = 0,
\]
$u - H$ is the real part of a holomorphic function in $\Omega_{L+1}$ vanishing at $\infty$ and $\mathbb{R}$-linear in $\alpha_m$. Hence there exist unique $\mathbb{F}^{(1)}_{mn}, \mathbb{F}^{(2)}_{mn} \in \mathbb{C}$ such that
\begin{equation}\label{eq:fptdef}
u(z) = H(z) - 2\,\mathrm{Re}\!\left[\sum_{n=1}^{\infty} \frac{\alpha_m \mathbb{F}^{(1)}_{mn} + \overline{\alpha_m}\,\mathbb{F}^{(2)}_{mn}}{4\pi n}\,w^{-n}\right],
\qquad z = \Psi(w),\ |w| > \rho_L.
\end{equation}

\begin{definition}[\cite{Choi:2023:GME}]
The matrices $\mathbb{F}^{(1)}(\Omega, \boldsymbol{\sigma}) = (\mathbb{F}^{(1)}_{mn})_{m,n=1}^{\infty}$ and $\mathbb{F}^{(2)}(\Omega, \boldsymbol{\sigma}) = (\mathbb{F}^{(2)}_{mn})_{m,n=1}^{\infty}$ are called the \emph{Faber polynomial polarization tensors} (FPTs) of $(\Omega, \boldsymbol{\sigma})$, where $\boldsymbol{\sigma} = (\sigma_0, \dots, \sigma_L)$.
\end{definition}

\section{Matrix expression for the FPTs}
\label{sec:fpt}

In this section, we express the FPTs of a multi-coated inclusion in terms of the conductivities and the exterior conformal mappings of the interfaces. We write the solution in each layer by a pair of holomorphic functions and relate their Laurent coefficients on adjacent interfaces by transfer matrices. Composing these relations from the background to the core gives a matrix expression for the FPTs, which reduces to that in \cite{Choi:2023:GME} for level-curve coatings. Since this expression involves continuation from each interface to the next inner one, we also derive a formulation that uses only the outward continuation and is uniquely solvable for every multi-coated inclusion.

\subsection{Complex representation}

\begin{lemma}\label{lem:rep}
There exist $\beta_j \in \mathbb{R}\setminus\{0\}$ ($\beta_{L+1} = 1$) and regular holomorphic $\varphi_j, \psi_j$ in $\Omega_j$, extending holomorphically across $\Gamma_{j-1}$ for $j \ge 1$, such that
\[
u = 2\beta_j\,\mathrm{Re}\big[\alpha_m\,\varphi_j + \overline{\alpha_m}\,\psi_j\big] \ \text{ in } \Omega_j \quad (\forall\,\alpha_m \in \mathbb{C}),
\]
\begin{equation}\label{eq:exterior}
\varphi_{L+1} = F_m + E^{(1)}, \qquad \psi_{L+1} = E^{(2)}, \qquad
E^{(i)} = -\sum_{n \ge 1} \frac{\mathbb{F}^{(i)}_{mn}}{4\pi n}\,\Phi^{-n} \quad (|\Phi| > \rho_L),
\end{equation}
\begin{equation}\label{eq:transfer}
\varphi_j = 2\lambda_j\,\varphi_{j+1} + \overline{\psi_{j+1}}, \qquad
\psi_j = 2\lambda_j\,\psi_{j+1} + \overline{\varphi_{j+1}} \qquad \text{on } \Gamma_j, \quad 0 \le j \le L.
\end{equation}
Conversely, regular holomorphic $\varphi_j, \psi_j$ satisfying~\eqref{eq:transfer} with $\varphi_{L+1} - F_m$, $\psi_{L+1}$ vanishing at $\infty$ give the solution $u$ of~\eqref{eq:trans}.
\end{lemma}

\begin{proof}
Since $\int_\ell \sigma_j \partial_\nu u\,ds = 0$ for closed loops $\ell \subset \Omega_j$, $u = \mathrm{Re}[G_j]$ with $G_j$ regular holomorphic in $\Omega_j$ and
\[
G_{L+1} = 2\alpha_m F_m + 2\big(\alpha_m E^{(1)} + \overline{\alpha_m} E^{(2)}\big).
\]
The transmission conditions on $\Gamma_j$ read
\[
\mathrm{Re}[G_j] = \mathrm{Re}[G_{j+1}], \qquad \sigma_j\,\partial_t \mathrm{Im}[G_j] = \sigma_{j+1}\,\partial_t \mathrm{Im}[G_{j+1}],
\]
where $\partial_t$ is the tangential derivative, and, after adjusting imaginary constants for $j = L, \dots, 0$, give
\[
G_j = b_j\big(2\lambda_j G_{j+1} + \overline{G_{j+1}}\big) \ \text{ on } \Gamma_j, \qquad b_j = \frac{\sigma_j - \sigma_{j+1}}{2\sigma_j}.
\]
With $\frac{1}{2} G_j = \beta_j(\alpha_m \varphi_j + \overline{\alpha_m} \psi_j)$, $\beta_j = b_j \cdots b_L$, and $\alpha_m = 1, i$, we obtain~\eqref{eq:exterior} and~\eqref{eq:transfer}.

Let $\mathcal{R}(\Psi_{j-1}(w)) = \Psi_{j-1}(\gamma_{j-1}^2/\overline{w})$ be the reflection across $\Gamma_{j-1}$ on a neighborhood $U$ of $\Gamma_{j-1}$ with $\mathcal{R}(U \cap \Omega_{j-1}) \subset \Omega_j$. By~\eqref{eq:transfer},
\[
\varphi_j = \frac{\varphi_{j-1} - \overline{\psi_j}}{2\lambda_{j-1}} \quad \text{on } \Gamma_{j-1}.
\]
Since $\overline{\psi_j \circ \mathcal{R}}$ is holomorphic in $U \cap \Omega_{j-1}$ and equals $\overline{\psi_j}$ on $\Gamma_{j-1}$, we define
\[
\varphi_j = \frac{\varphi_{j-1} - \overline{\psi_j \circ \mathcal{R}}}{2\lambda_{j-1}} \quad \text{in } U \cap \Omega_{j-1}.
\]
Then $\varphi_j$ is continuous in $U$, hence holomorphic in $U$ by Morera's theorem. In the same way,
\[
\psi_j = \frac{\psi_{j-1} - \overline{\varphi_j \circ \mathcal{R}}}{2\lambda_{j-1}} \quad \text{in } U \cap \Omega_{j-1}
\]
extends $\psi_j$ holomorphically across $\Gamma_{j-1}$. Since $\varphi_{j+1}$ and $\psi_{j+1}$ extend holomorphically across $\Gamma_j$ for $0 \le j \le L$,~\eqref{eq:transfer} shows that $\varphi_j$ and $\psi_j$ are real-analytic on $\Gamma_j$. The converse follows by reversing these steps.
\end{proof}

\subsection{Transfer between adjacent interfaces}

For $j = 1, \dots, L$, define $M_j, N_j, K_j$ by
\begin{equation}\label{eq:MNK}
F_m^j(\Psi_{j-1}(w)) = \sum_{k=0}^{m} (M_j)_{mk} w^k + \sum_{k \ge 1} (N_j)_{mk} w^{-k}, \qquad
\big(\Phi_j(\Psi_{j-1}(w))\big)^{-n} = \sum_{k \ge n} (K_j)_{nk} w^{-k},
\end{equation}
retaining $m, k \ge 1$ in $M_j$. For $j = L+1$, replace $F_m^{L+1}, \Phi_{L+1}$ by $F_m, \Phi$ of the core.

\begin{lemma}\label{lem:layer}
Let $1 \le j \le L$, $f$ be real-analytic on $\Gamma_j$, and $\hat{f}_k$ be the Laurent coefficients of $f \circ \Psi_j$ on $|w| = \gamma_j$. Then $f = g|_{\Gamma_j}$ for some $g$ holomorphic in $\Omega_j$ and across $\Gamma_{j-1}$ if and only if
\begin{equation}\label{eq:thick}
\limsup_{k \to \infty} \Big|\sum_{n=1}^{k} (K_j)_{nk}\Big(\hat{f}_{-n} - \sum_{l \ge 1} (C_j)_{ln}\hat{f}_l\Big)\Big|^{1/k} < \gamma_{j-1}.
\end{equation}
In this case, the Laurent coefficients $\hat{g}_k$ of $g \circ \Psi_{j-1}$ on $|w| = \gamma_{j-1}$ are, for $k \ge 1$,
\[
\hat{g}_k = \sum_{m \ge k} (M_j)_{mk}\hat{f}_m, \qquad
\hat{g}_{-k} = \sum_{m \ge 1} (N_j)_{mk}\hat{f}_m + \sum_{n=1}^{k} (K_j)_{nk}\Big(\hat{f}_{-n} - \sum_{l \ge 1} (C_j)_{ln}\hat{f}_l\Big).
\]
\end{lemma}

\begin{proof}
By Lemma~\ref{lem:faber}, $f = P + E$ on $\Gamma_j$ with
\[
P = \sum_{m \ge 0} \hat{f}_m F_m^j, \qquad E(\Psi_j(w)) = \sum_{n \ge 1}\Big(\hat{f}_{-n} - \sum_{l \ge 1} (C_j)_{ln}\hat{f}_l\Big) w^{-n},
\]
so $g$ exists if and only if $E$ extends holomorphically across $\Gamma_{j-1}$. By~\eqref{eq:MNK},
\[
E(\Psi_{j-1}(w)) = \sum_{n \ge 1} \Big(\hat{f}_{-n} - \sum_{l \ge 1} (C_j)_{ln}\hat{f}_l\Big) \big(\Phi_j(\Psi_{j-1}(w))\big)^{-n} = \sum_{k \ge 1}\sum_{n=1}^{k} (K_j)_{nk}\Big(\hat{f}_{-n} - \sum_{l \ge 1} (C_j)_{ln}\hat{f}_l\Big) w^{-k},
\]
since $(K_j)_{nk} = 0$ for $k < n$. This series is holomorphic near $\{|w| \ge \gamma_{j-1}\}$ if and only if~\eqref{eq:thick} holds. Expanding $P \circ \Psi_{j-1}$ by~\eqref{eq:MNK} gives $\hat{g}_{\pm k}$.
\end{proof}

\subsection{Transfer-matrix expression}

Fix $m \ge 1$ and let $(E^{(i)})^-$ be the Laurent coefficients of $E^{(i)} \circ \Psi_L$ at $\infty$, with $E^{(i)}$ as in~\eqref{eq:exterior}. Starting from
\begin{equation}\label{eq:start}
p_{L+1}^+ = F_m^+, \qquad p_{L+1}^- = F_m^- + \big(E^{(1)}\big)^-, \qquad
q_{L+1}^+ = 0, \qquad q_{L+1}^- = \big(E^{(2)}\big)^-,
\end{equation}
where $F_m^\pm$ are the Laurent coefficients of $F_m \circ \Psi_L$, define recursively for $j = L, \dots, 0$, in accordance with~\eqref{eq:transfer} and~\eqref{eq:conj},
\begin{equation}\label{eq:gh}
\begin{aligned}
g_j^+ &= 2\lambda_j p_{j+1}^+ + \gamma_j^{-2\mathbb{N}}\,\overline{q_{j+1}^-}, \qquad &
g_j^- &= 2\lambda_j p_{j+1}^- + \gamma_j^{2\mathbb{N}}\,\overline{q_{j+1}^+}, \\
h_j^+ &= 2\lambda_j q_{j+1}^+ + \gamma_j^{-2\mathbb{N}}\,\overline{p_{j+1}^-}, \qquad &
h_j^- &= 2\lambda_j q_{j+1}^- + \gamma_j^{2\mathbb{N}}\,\overline{p_{j+1}^+},
\end{aligned}
\end{equation}
and, for $j \ge 1$,
\begin{equation}\label{eq:pq}
p_j^+ = M_j^T g_j^+, \qquad p_j^- = N_j^T g_j^+ + K_j^T\big(g_j^- - C_j^T g_j^+\big),
\end{equation}
with $q_j^\pm$ defined in the same way from $h_j^\pm$. By Lemmas~\ref{lem:rep} and~\ref{lem:layer}, the series in~\eqref{eq:gh}--\eqref{eq:pq} converge, and $g_j^\pm, h_j^\pm$ are the Laurent coefficients of $\varphi_j \circ \Psi_j, \psi_j \circ \Psi_j$ on $|w| = \gamma_j$. Since $\varphi_0, \psi_0$ are holomorphic in $D$, Lemma~\ref{lem:faber} gives
\begin{equation}\label{eq:c3}
g_0^- = C^T g_0^+, \qquad h_0^- = C^T h_0^+.
\end{equation}

Introduce the conductivity transfer matrices ($j = 0, \dots, L$)
\[
T_j = \frac{1}{2}\!\left(1 - \frac{\sigma_{j+1}}{\sigma_j}\right)
\begin{bmatrix}
2\lambda_j I & 0 & 0 & \gamma_j^{-2\mathbb{N}} \\
0 & 2\lambda_j I & \gamma_j^{2\mathbb{N}} & 0 \\
0 & \gamma_j^{-2\mathbb{N}} & 2\lambda_j I & 0 \\
\gamma_j^{2\mathbb{N}} & 0 & 0 & 2\lambda_j I
\end{bmatrix}
\]
and the geometric transfer matrices ($j = 0, \dots, L+1$)
\[
B_j = \begin{bmatrix}
M_j^T & 0 & 0 & 0 \\
N_j^T - K_j^T C_j^T & K_j^T & 0 & 0 \\
0 & 0 & \overline{M_j}^T & 0 \\
0 & 0 & \overline{N_j}^T - \overline{K_j}^T\,\overline{C_j}^T & \overline{K_j}^T
\end{bmatrix},
\]
with $M_0 = K_0 = I$, $N_0 = 0$, $C_0 = C$, and $C_{L+1} = 0$, and define the composite transfer operator
\[
Q = B_0 T_0 B_1 T_1 \cdots B_L T_L B_{L+1}
= \begin{bmatrix}
Q_{11} & Q_{12} & Q_{13} & Q_{14} \\
Q_{21} & Q_{22} & Q_{23} & Q_{24} \\
\overline{Q_{13}} & \overline{Q_{14}} & \overline{Q_{11}} & \overline{Q_{12}} \\
\overline{Q_{23}} & \overline{Q_{24}} & \overline{Q_{21}} & \overline{Q_{22}}
\end{bmatrix}.
\]

\begin{proposition}\label{prop:main}
The second and fourth block rows of
\begin{equation}\label{eq:main}
Q \begin{bmatrix}
I \\
-(4\pi \mathbb{N})^{-1} \big(\mathbb{F}^{(1)}\big)^T \\
0 \\
-(4\pi \mathbb{N})^{-1} \big(\overline{\mathbb{F}^{(2)}}\big)^T
\end{bmatrix}
\end{equation}
evaluated from right to left by~\eqref{eq:start}--\eqref{eq:pq}, vanish.
\end{proposition}

\begin{proof}
By~\eqref{eq:MNK}, $B_{L+1}$ maps the $m$-th column of the block column in~\eqref{eq:main} to
\[
\big(p_{L+1}^+,\ p_{L+1}^-,\ \overline{q_{L+1}^+},\ \overline{q_{L+1}^-}\big)^T,
\]
with finite sums since $(K_{L+1})_{nk} = 0$ for $k < n$. The factors $T_j$ and $B_j$ implement~\eqref{eq:gh} and~\eqref{eq:pq}, and
\[
B_0\big(g_0^+,\ g_0^-,\ \overline{h_0^+},\ \overline{h_0^-}\big)^T = \big(g_0^+,\ g_0^- - C^T g_0^+,\ \overline{h_0^+},\ \overline{h_0^-} - \overline{C}^T \overline{h_0^+}\big)^T.
\]
Since $\prod_{j=0}^L \frac{1}{2}(1 - \sigma_{j+1}/\sigma_j) \neq 0$, \eqref{eq:c3} gives the vanishing of the second and fourth block rows.
\end{proof}

\begin{theorem}\label{thm:fpt}
Assume that the iterated sums defining the entries of $Q$ and of~\eqref{eq:main} converge absolutely, and that $\overline{Q_{22}}$ and $Q_{22} - Q_{24}\overline{Q_{22}}^{\,-1}\overline{Q_{24}}$ have inverses for which all products of infinite matrices below converge absolutely. Then
\begin{align*}
\mathbb{F}^{(1)}(\Omega, \boldsymbol{\sigma}) &= 4\pi \left[\Big(Q_{22} - Q_{24}\overline{Q_{22}}^{\,-1}\overline{Q_{24}}\Big)^{-1}\Big(Q_{21} - Q_{24}\overline{Q_{22}}^{\,-1}\overline{Q_{23}}\Big)\right]^T \mathbb{N}, \\
\mathbb{F}^{(2)}(\Omega, \boldsymbol{\sigma}) &= 4\pi \left[\Big(Q_{22} - Q_{24}\overline{Q_{22}}^{\,-1}\overline{Q_{24}}\Big)^{-1}\Big(Q_{23} - Q_{24}\overline{Q_{22}}^{\,-1}\overline{Q_{21}}\Big)\right]^T \mathbb{N}.
\end{align*}
\end{theorem}

\begin{proof}
By Proposition~\ref{prop:main}, the second and fourth block rows of~\eqref{eq:main} give
\begin{align*}
Q_{22}(4\pi \mathbb{N})^{-1}(\mathbb{F}^{(1)})^T + Q_{24}(4\pi \mathbb{N})^{-1}(\overline{\mathbb{F}^{(2)}})^T &= Q_{21}, \\
\overline{Q_{24}}(4\pi \mathbb{N})^{-1}(\mathbb{F}^{(1)})^T + \overline{Q_{22}}(4\pi \mathbb{N})^{-1}(\overline{\mathbb{F}^{(2)}})^T &= \overline{Q_{23}}.
\end{align*}
Eliminating $(\overline{\mathbb{F}^{(2)}})^T$ yields $\mathbb{F}^{(1)}$. Conjugating both equations and eliminating $(\overline{\mathbb{F}^{(1)}})^T$ yields $\mathbb{F}^{(2)}$.
\end{proof}

\begin{remark}[Conformal level-curve coatings]
If $\Gamma_j = \Psi(\{|w|=\gamma_j\})$ for $1 \le j \le L$, then
\[
M_j = K_j = I, \qquad N_j = C_j = C, \qquad B_j = I,
\]
and Theorem~\ref{thm:fpt} reduces to \cite[Theorem~5.2]{Choi:2023:GME}.
\end{remark}

\subsection{Well-posed formulation}

By Lemma~\ref{lem:layer}, $K_j^T$ is the inward continuation from $\Gamma_j$ to $\Gamma_{j-1}$, which is unbounded from $L^2(\Gamma_j)$ to $L^2(\Gamma_{j-1})$. For general coatings, the truncated product in Theorem~\ref{thm:fpt} thus becomes ill-conditioned (Remark~\ref{rem:check}). We therefore reformulate~\eqref{eq:transfer} so that only $K_j^{-1}$ appears.

For $\gamma > 0$, let $\mathcal{H}_\gamma^\pm$ be the real Hilbert spaces of complex sequences with norms
\[
\|(a_k)_{k \ge 0}\|_{\mathcal{H}_\gamma^+}^2 = \sum_{k \ge 0}|a_k|^2\gamma^{2k}, \qquad
\|(a_k)_{k \ge 1}\|_{\mathcal{H}_\gamma^-}^2 = \sum_{k \ge 1}|a_k|^2\gamma^{-2k},
\]
and $\mathcal{H}_\gamma = \mathcal{H}_\gamma^+ \times \mathcal{H}_\gamma^- \cong L^2(\{|w| = \gamma\})$ via $(a^+, a^-) \mapsto \sum_{k \ge 0} a^+_k w^k + \sum_{k \ge 1} a^-_k w^{-k}$. Faber indices now start from $0$, with $F_0^j = 1$ and $(C_j)_{0n} = 0$. Accordingly, $M_j$ is extended to $m, k \ge 0$ by $(M_j)_{00} = 1$ and $(M_j)_{0k} = 0$ for $k \ge 1$, and $N_j$ to $m \ge 0$ by $(N_j)_{0k} = 0$. Conjugation acts on the modes $k \ge 1$ by~\eqref{eq:conj} and on the mode $k = 0$ by complex conjugation. With $\Psi_{L+1} = \Psi$, define $U_j$ ($1 \le j \le L+1$) by
\begin{equation}\label{eq:U}
\big(\Phi_{j-1}(\Psi_j(w))\big)^{-k} = \sum_{n \ge k} (U_j)_{kn}\, w^{-n}, \qquad k \ge 1.
\end{equation}
By Lemma~\ref{lem:compact}, $U_j = K_j^{-1}$.

For $X = (\theta_j, \vartheta_j, \xi_j, \eta_j)_{j=0}^{L} \in \mathcal{X} = \prod_{j=0}^{L}\big(\mathcal{H}^+_{\gamma_j}\big)^2 \times \big(\mathcal{H}^-_{\gamma_j}\big)^2$, let
\[
P_j = \sum_{k \ge 0}\theta_{j,k}F_k^j, \qquad \widetilde{P}_j = \sum_{k \ge 0}\vartheta_{j,k}F_k^j, \qquad
E_j = \sum_{k \ge 1}\xi_{j,k}\,\Phi_j^{-k}, \qquad \widetilde{E}_j = \sum_{k \ge 1}\eta_{j,k}\,\Phi_j^{-k},
\]
with $E_{-1} = \widetilde{E}_{-1} = P_{L+1} = \widetilde{P}_{L+1} = 0$, and define $\mathcal{A}X \in \mathcal{Y} = \prod_{j=0}^{L}\mathcal{H}_{\gamma_j}^2$ as the Laurent coefficients on $|w| = \gamma_j$ of
\[
\Big(P_j + E_{j-1} - 2\lambda_j(P_{j+1} + E_j) - \overline{\widetilde{P}_{j+1} + \widetilde{E}_j},\ \
\widetilde{P}_j + \widetilde{E}_{j-1} - 2\lambda_j(\widetilde{P}_{j+1} + \widetilde{E}_j) - \overline{P_{j+1} + E_j}\Big) \circ \Psi_j,
\]
$0 \le j \le L$, where, by~\eqref{eq:faber},~\eqref{eq:MNK}, and~\eqref{eq:U},
\[
\begin{aligned}
&(P_j \circ \Psi_j)^\pm = \big(\theta_j,\ C_j^T\theta_j\big), &\quad &(E_{j-1} \circ \Psi_j)^- = U_j^T\xi_{j-1}, \\
&(P_{j+1} \circ \Psi_j)^\pm = \big(M_{j+1}^T\theta_{j+1},\ N_{j+1}^T\theta_{j+1}\big), &\quad &(E_j \circ \Psi_j)^- = \xi_j,
\end{aligned}
\]
with the mode $k = 0$ included. Let
\[
b_m = \big(0, \dots, 0,\ (2\lambda_L F_m,\ \overline{F_m}) \circ \Psi_L\big) \in \mathcal{Y}
\]
in Laurent coefficients. Then $\mathcal{A}X = b_m$ is the system~\eqref{eq:transfer}.

\begin{theorem}\label{thm:wellposed}
For every multi-coated inclusion and $m \ge 1$, $\mathcal{A} : \mathcal{X} \to \mathcal{Y}$ is a bounded bijection. Moreover, for $q$ as in Lemma~\ref{lem:compact}, which is independent of $m$, there exists $c_m > 0$ such that $X = \mathcal{A}^{-1}b_m$ satisfies
\begin{equation}\label{eq:decay}
\big(|\theta_{j,k}| + |\vartheta_{j,k}|\big)\gamma_j^{\,k} + \big(|\xi_{j,k}| + |\eta_{j,k}|\big)\gamma_j^{-k} \le c_m q^k
\end{equation}
and
\[
\mathbb{F}^{(1)}_{mn} = -4\pi n \sum_{k=1}^{n} \xi_{L,k}\,(U_{L+1})_{kn}, \qquad
\mathbb{F}^{(2)}_{mn} = -4\pi n \sum_{k=1}^{n} \eta_{L,k}\,(U_{L+1})_{kn}, \qquad n \ge 1.
\]
\end{theorem}

\begin{proof}
Let $\mathcal{A}_0X$ be the Laurent coefficients of
\[
\Big(\sum_{k \ge 0}\theta_{j,k}w^k - 2\lambda_j\sum_{k \ge 1}\xi_{j,k}w^{-k} - \overline{\sum_{k \ge 1}\eta_{j,k}w^{-k}},\ \
\sum_{k \ge 0}\vartheta_{j,k}w^k - 2\lambda_j\sum_{k \ge 1}\eta_{j,k}w^{-k} - \overline{\sum_{k \ge 1}\xi_{j,k}w^{-k}}\Big)
\]
on $|w| = \gamma_j$, and $\mathcal{A}_1 = \mathcal{A} - \mathcal{A}_0$. Since $\lambda_j \neq 0$, the negative modes of $\mathcal{A}_0X$ determine $\xi_j, \eta_j$, and then the nonnegative modes determine $\theta_j, \vartheta_j$. Hence $\mathcal{A}_0$ is a bounded bijection. Since $\mathcal{A}_1$ is Hilbert--Schmidt by Lemma~\ref{lem:compact}, $\mathcal{A}$ is bounded and
\[
\mathcal{A}_0^{-1}\mathcal{A} = I + \mathcal{A}_0^{-1}\mathcal{A}_1
\]
is Fredholm of index zero. It therefore suffices to show that $\mathcal{A}$ is injective.

To this end, and to identify the FPTs, let $\mathcal{A}X = t\,b_m$ with $t \in \{0, 1\}$, so that
\[
X = \mathcal{A}_0^{-1}\big(t\,b_m - \mathcal{A}_1X\big).
\]
We write every coefficient in the normalized form in which the norms of $\mathcal{X}$ and $\mathcal{Y}$ become $\ell^2$ norms, that is, a coefficient of $w^{\pm k}$ on $|w| = \gamma_j$ is multiplied by $\gamma_j^{\pm k}$. By Lemma~\ref{lem:compact}, every entry of $\mathcal{A}_1$ that maps a normalized coefficient of order $n$ to one of order $k$ is bounded by $c\, q^{k+n}$. The Cauchy--Schwarz inequality gives
\[
\big|(\mathcal{A}_1X)_k\big| \le c\, q^k \Big(\sum_{n \ge 0} q^{2n}\Big)^{1/2}\|X\|_{\mathcal{X}} = \frac{c}{\sqrt{1 - q^2}}\, q^k\,\|X\|_{\mathcal{X}},
\]
and, by Lemma~\ref{lem:compact} again, the normalized coefficients of $b_m$ of order $k$ are bounded by $c_m q^k$. Since $\mathcal{A}_0$ couples only the modes $k$ and $-k$ on each interface and its inverse is bounded uniformly in $k$, we obtain~\eqref{eq:decay}. Thus $P_j, \widetilde{P}_j$ are holomorphic near $\overline{\mathrm{int}(\Gamma_j)}$, $E_j, \widetilde{E}_j$ are holomorphic near $\overline{\mathrm{ext}(\Gamma_j)}$ with $E_j(\infty) = \widetilde{E}_j(\infty) = 0$, and
\[
\varphi_j = P_j + E_{j-1}, \quad \psi_j = \widetilde{P}_j + \widetilde{E}_{j-1} \quad (j \le L), \qquad
\varphi_{L+1} = t\,F_m + E_L, \quad \psi_{L+1} = \widetilde{E}_L
\]
satisfy~\eqref{eq:transfer}. By Lemma~\ref{lem:rep} with $t\,F_m$ in place of $F_m$, $u = 2\beta_j\,\mathrm{Re}[\alpha_m\varphi_j + \overline{\alpha_m}\psi_j]$ solves~\eqref{eq:trans} with $H = 2t\,\mathrm{Re}[\alpha_m F_m]$.

If $t = 0$, then $u = 0$ for $\alpha_m = 1, i$, so
\[
\mathrm{Re}[\varphi_j + \psi_j] = \mathrm{Im}[\varphi_j - \psi_j] = 0 \quad \text{in } \Omega_j.
\]
Thus $\varphi_j, \psi_j$ are constant, and~\eqref{eq:transfer} with $\varphi_{L+1}(\infty) = \psi_{L+1}(\infty) = 0$ gives $\varphi_j = \psi_j = 0$. Since $P_j = -E_{j-1}$ on $\Omega_j$ extends to an entire function vanishing at $\infty$,
\[
P_j = E_{j-1} = \widetilde{P}_j = \widetilde{E}_{j-1} = 0,
\]
that is, $X = 0$. Hence $\mathcal{A}$ is a bounded bijection.

If $t = 1$, then $u$ is the solution to~\eqref{eq:trans}, and comparing its two representations in $\Omega_{L+1}$ given by Lemma~\ref{lem:rep} yields, for all $\alpha_m$,
\[
\mathrm{Re}\big[\alpha_m(E^{(1)} - E_L) + \overline{\alpha_m}(E^{(2)} - \widetilde{E}_L)\big] = 0, \quad \text{so} \quad E^{(1)} = E_L, \quad E^{(2)} = \widetilde{E}_L.
\]
To compare the expansions of $E_L$ and $E^{(1)}$, note that by~\eqref{eq:U}, for $|\Phi| > \rho$ with $\rho$ sufficiently large,
\[
\Phi_L^{-k} = \sum_{n \ge k}(U_{L+1})_{kn}\Phi^{-n}, \qquad |(U_{L+1})_{kn}| \le \rho^n s^{-k}, \qquad s = \min_{|\Phi| = \rho}|\Phi_L| > \gamma_L.
\]
By~\eqref{eq:decay}, the double series for $E_L$ converges absolutely, and comparing it with~\eqref{eq:exterior} yields the formulas for the FPTs.
\end{proof}

Let $\Pi_K$ be the orthogonal projection onto the coefficients of order at most $K$.

\begin{corollary}\label{cor:section}
For all sufficiently large $K$, $\Pi_K\mathcal{A}\Pi_K X_K = \Pi_K b_m$ has a unique solution $X_K \in \Pi_K\mathcal{X}$, and $\|\mathcal{A}^{-1}b_m - X_K\|_{\mathcal{X}} \le c_m q^K$ with a constant $c_m > 0$ independent of $K$.
\end{corollary}

\begin{proof}
Let $X = \mathcal{A}^{-1}b_m$ and $\mathcal{T} = \mathcal{A}_0^{-1}\mathcal{A}_1$, which is compact. Since $\mathcal{A}_0\Pi_K = \Pi_K\mathcal{A}_0$,
\[
(I + \Pi_K\mathcal{T}\Pi_K)X_K = \Pi_K\mathcal{A}_0^{-1}b_m, \qquad
(I + \Pi_K\mathcal{T}\Pi_K)(\Pi_KX - X_K) = -\Pi_K\mathcal{T}(I - \Pi_K)X.
\]
Since $\|\mathcal{T} - \Pi_K\mathcal{T}\Pi_K\| \to 0$, $(I + \Pi_K\mathcal{T}\Pi_K)^{-1}$ exists and is uniformly bounded for all sufficiently large $K$ \cite{Kress:2014:LIE}, and $\|X - X_K\|_{\mathcal{X}} \le c\,\|(I - \Pi_K)X\|_{\mathcal{X}} \le c_m q^K$ by~\eqref{eq:decay}.
\end{proof}

\section{Neutral inclusions}
\label{sec:neutral}

Neutrality to all uniform fields means that the first rows of both FPTs vanish. With finitely many shape and conductivity parameters, we can in general impose only finitely many of these conditions, and we therefore consider inclusions neutral up to a prescribed order. We show that their limits as the order tends to infinity are exactly neutral, prove that every core with analytic boundary admits such coatings when they are large compared with the core, and construct them numerically for coatings of moderate size.

\begin{definition}
$\Omega$ is \emph{neutral to all uniform fields} if $u = H$ in $\Omega_{L+1}$ for $H = 2\,\mathrm{Re}[\alpha_1 F_1]$ and every $\alpha_1 \in \mathbb{C}$.
\end{definition}

By~\eqref{eq:fptdef} and unique continuation, $\Omega$ is neutral to all uniform fields if and only if $\mathbb{F}^{(1)}_{1n} = \mathbb{F}^{(2)}_{1n} = 0$ for all $n \ge 1$. Since $U_{L+1}$ is unit upper triangular (Lemma~\ref{lem:compact}), Theorem~\ref{thm:wellposed} gives
\[
\Omega \ \text{is neutral to all uniform fields} \iff \xi_L = \eta_L = 0 \quad \text{for } X = \mathcal{A}^{-1}b_1.
\]

We say that $\Omega$ is neutral of order $N$ if
\begin{equation}\label{eq:orderN_fpt}
\mathbb{F}^{(1)}_{1n} = \mathbb{F}^{(2)}_{1n} = 0, \qquad 1 \le n \le N.
\end{equation}
Let $(m_{ij})_{i,j=1}^2$ be the polarization tensor of $\Omega$, that is, the first-order GPT. Since it is symmetric \cite{Ammari:2014:RIC,Ammari:2007:PMT},
\begin{equation}\label{eq:real}
\mathbb{F}^{(2)}_{11} = m_{11} + m_{22} + i\,(m_{12} - m_{21}) = m_{11} + m_{22} \in \mathbb{R},
\end{equation}
and~\eqref{eq:orderN_fpt} consists of $4N - 1$ real equations.

\begin{proposition}\label{prop:limit}
Let $\Omega^{(N)}$ be multi-coated inclusions with the core $D$, $\sigma_j^{(N)} \to \sigma_j$, and $\Gamma_j^{(N)} \to \Gamma_j$ uniformly as parametrized curves, where $(\Gamma_j, \sigma_j)$ defines a multi-coated inclusion $\Omega$. If $\mathbb{F}^{(i)}_{1n}(\Omega^{(N)}) \to 0$ for all $n$ and $i$, for instance if $\Omega^{(N)}$ is neutral of order $N$, then $\Omega$ is neutral to all uniform fields.
\end{proposition}

\begin{proof}
Let $u_N, u$ solve~\eqref{eq:trans} for $\Omega^{(N)}, \Omega$ with $H = 2\,\mathrm{Re}[\alpha_1 F_1]$, and let $B = \{|z| < r\}$ contain $\Omega$ and every $\Omega^{(N)}$. Since the winding numbers of $\Gamma_j^{(N)}$ and $\Gamma_j$ about each $z \notin \bigcup_j \Gamma_j$ coincide for large $N$, we have $\sigma^{(N)} \to \sigma$ a.e.\ and $c_1 \le \sigma^{(N)} \le c_2$ for positive constants $c_1, c_2$. The function $w_N = u_N - u$ satisfies
\[
\nabla\cdot\sigma^{(N)}\nabla w_N = \nabla\cdot(\sigma - \sigma^{(N)})\nabla u \quad \text{in } \mathbb{R}^2, \qquad w_N = O(|z|^{-1}),
\]
and testing with $w_N$ gives, by dominated convergence,
\[
\|\nabla w_N\|_{L^2(\mathbb{R}^2)} \le \frac{1}{c_1}\big\|(\sigma - \sigma^{(N)})\nabla u\big\|_{L^2(B)} \to 0.
\]
Since $w_N$ is harmonic in $|z| > r$, its expansion in $z^{-k}$, $k \ge 1$, yields
\[
\sup_{|z| \ge 3r}|w_N| \le \|\nabla w_N\|_{L^2(\mathbb{R}^2)} \to 0.
\]
For $R$ with $\Psi(\{|w| = R\}) \subset \{|z| \ge 3r\}$,~\eqref{eq:fptdef} gives
\[
\alpha_1\mathbb{F}^{(1)}_{1n}(\Omega^{(N)}) + \overline{\alpha_1}\,\mathbb{F}^{(2)}_{1n}(\Omega^{(N)}) = -2nR^n\int_0^{2\pi} (u_N - H)\big(\Psi(Re^{it})\big)\,e^{int}\,dt,
\]
and likewise for $\Omega$. Letting $N \to \infty$ gives $\mathbb{F}^{(i)}_{1n}(\Omega) = 0$ for all $n$, and $u = H$ in $\Omega_{L+1}$ by unique continuation.
\end{proof}

The analyticity of the limit interfaces is used only for the existence of $u$. Hence the conclusion remains valid for Lipschitz limit interfaces, possibly touching each other, as long as $\Gamma_L$ is a Jordan curve.

\subsection{Existence of coatings neutral of order \texorpdfstring{$N$}{N}}

\begin{theorem}\label{thm:exist}
Let $D$ be a simply connected bounded domain with analytic boundary, $z_0 \in D$, $\sigma_0 > 0$, $N \ge 1$, $0 < \gamma_1 < \gamma_2$, and $\sigma_1 \in (0, \infty) \setminus \{1, \sigma_0\}$. Let $\sigma_2^*$ be the positive root of
\begin{equation}\label{eq:neutral_disk_root}
(1 - r)\,\sigma_2^2 + (\sigma_1 - 1)(1 + r)\,\sigma_2 - \sigma_1(1 - r) = 0, \qquad r = \Big(\frac{\gamma_1}{\gamma_2}\Big)^2.
\end{equation}
Then there exists $R_0 > 0$ such that, for every $R \ge R_0$, there exist $\sigma_2 \in (0, \infty) \setminus \{1, \sigma_1\}$ and
\[
\Psi_1(w) = z_0 + w + \sum_{k=1}^{N} R^{k+1} a_{1,k}\,w^{-k}, \qquad
\Psi_2(w) = z_0 + w + \sum_{k=0}^{N-2} R^{k+1} a_{2,k}\,w^{-k},
\]
for which $\Gamma_j = \Psi_j(\{|w| = R\gamma_j\})$ are analytic Jordan curves with $\partial D \Subset \Gamma_1 \Subset \Gamma_2$ and the double-coated inclusion with conductivities $\sigma_0, \sigma_1, \sigma_2$ is neutral of order $N$. Here $a_{j,k}$ and $\sigma_2$ depend real-analytically on $R^{-1} \in [0, R_0^{-1}]$, with $a_{j,k} = 0$ and $\sigma_2 = \sigma_2^*$ at $R^{-1} = 0$.
\end{theorem}

In Theorem~\ref{thm:exist}, the conformal radius of $\Gamma_j$ is $R\gamma_j$. The positive root $\sigma_2^*$ makes the concentric coated disk with conductivities $\sigma_1, \sigma_2^*$ and radii $\gamma_1, \gamma_2$ neutral \cite{Hashin:1962:EMH}. We shrink the core by a factor $\delta = R^{-1}$, so that at $\delta = 0$ the core disappears and the coated disk is neutral. The $4N - 1$ real equations in~\eqref{eq:orderN_fpt} are matched by the $4N - 1$ real unknowns formed by $\sigma_2$ and the real and imaginary parts of $a_{j,k}$, and their linearization at the coated disk is invertible. The implicit function theorem then gives the solution for small $\delta$. The proof is given in Appendix~\ref{app:exist}.

Small cores and the simultaneous variation of the interfaces and the conductivities are also considered in \cite{Deng:2026:EHO}. There, $L$ coatings cancel all GPTs up to order $L$, where the core has sufficiently high rotational symmetry or is a small perturbation of a disk. For cores without symmetry, the invertibility of the linearization is assumed, and it is verified with computer assistance in an example with $L = 3$ \cite[Theorems~6.2 and~6.4]{Deng:2026:EHO}. If the core is invariant under the rotation by $2\pi/(N+2)$, then for every coating with the same symmetry there is a conductivity for which the inclusion is neutral of order $N$ \cite[Corollary~3.2]{Deng:2026:EHO}. Theorem~\ref{thm:exist} requires large coatings and concerns only uniform fields, but the core needs neither symmetry nor closeness to a disk, two coatings suffice for every $N$, and the linearization is always invertible.

\subsection{Numerical construction}

We construct inclusions neutral of order $N$ with $L = 2, 3$. Let $L = 2$, and fix a core with $\gamma_0 = 1$ together with $\sigma_0$ and $\gamma_2$. If the core is symmetric with respect to the real axis, we set
\[
\Psi_j(w) = w + \sum_{k=1}^{N} a_{j,k}\, w^{-k}, \qquad a_{j,k} \in \mathbb{R}, \quad j = 1, 2.
\]
Setting the constant terms to zero is a restriction and not a normalization. Theorem~\ref{thm:exist} does not apply here, since its proof uses the constant term of $\Psi_2$ and a small core.

We find $\boldsymbol{x} = \big(\gamma_1, \ln\sigma_1, \ln\sigma_2, a_{1,1}\gamma_1^{-2}, \dots, a_{1,N}\gamma_1^{-N-1}, a_{2,1}\gamma_2^{-2}, \dots, a_{2,N}\gamma_2^{-N-1}\big) \in \mathbb{R}^{2N+3}$ satisfying
\begin{equation}\label{fx:condition}
\boldsymbol{f}(\boldsymbol{x}) = 0,
\end{equation}
where $\boldsymbol{f} = (f_1,\dots,f_{2N}) : \mathbb{R}^{2N+3}\to\mathbb{R}^{2N}$ is given by
\[
f_n = \frac{\mathbb{F}^{(1)}_{1n}}{4\pi n\gamma_2^{\,n}}, \qquad f_{N+n} = \frac{\mathbb{F}^{(2)}_{1n}}{4\pi n\gamma_2^{\,n}}, \qquad 1 \le n \le N.
\]
Since $u(\overline{z})$ solves~\eqref{eq:trans} with $\overline{\alpha_1}$ in place of $\alpha_1$, $\boldsymbol{f}$ is real. For a core without symmetry, we take $a_{j,k} \in \mathbb{C}$ and replace the scaled $a_{j,k}$ and the entries of $\boldsymbol{f}$ by their real and imaginary parts, so that $\boldsymbol{x} \in \mathbb{R}^{4N+3}$ and $\boldsymbol{f} \in \mathbb{R}^{4N}$. By~\eqref{eq:real}, only $4N - 1$ of these equations are independent. For $L = 3$, we fix $\gamma_3$ instead of $\gamma_2$, scale the entries of $\boldsymbol{f}$ by $\gamma_3^{\,n}$, and add $\gamma_2$, $\ln\sigma_3$, and $a_{3,1}\gamma_3^{-2}, \dots, a_{3,N}\gamma_3^{-N-1}$ to the unknowns.

The solutions of~\eqref{fx:condition} thus generically form families, of dimension $3$ for $L = 2$ and $N + 5$ for $L = 3$ if the core is symmetric, and of dimension $4$ for $L = 2$ without symmetry. We do not fix the remaining parameters. The solutions reported below are those reached by the following continuation from the concentric coated disk.

We solve~\eqref{fx:condition} by the Levenberg--Marquardt iteration combined with Gauss--Newton steps, where an iterate is accepted only if $\Gamma_0 \Subset \cdots \Subset \Gamma_L$ remain Jordan curves separated by a distance of at least $0.03$ (Appendix~\ref{app:solver}). Starting from the neutral concentric coated disk with $\gamma_2 = 2.4$ \cite{Hashin:1962:EMH}, we solve successively along
\[
a_k \to t\,a_k \quad (t \uparrow 1), \qquad
\gamma_2 = 2.4,\ 2.35,\ \dots,\ 1.65, \qquad
N = 8 \to 16,
\]
where $a_k$ are the Laurent coefficients of $\Psi$, each step starting from the previous solution (Appendix~\ref{app:cont}).

We write $u = H + \sum_{j=0}^{L} \mathcal{S}_{\Gamma_j}[\phi_j]$ with single-layer potentials $\mathcal{S}_{\Gamma_j}$ and densities $\phi_j$ solving the boundary integral equations in \cite{Ammari:2007:PMT}. Since $\ln(\Psi(w) - \zeta) = \ln w - \sum_{n \ge 1} F_n(\zeta)\,w^{-n}/n$ by~\eqref{eq:faber},~\eqref{eq:fptdef} gives
\begin{equation}\label{eq:fpt_bie}
\alpha_1\mathbb{F}^{(1)}_{1n} + \overline{\alpha_1}\,\mathbb{F}^{(2)}_{1n} = \sum_{j=0}^{L} \int_{\Gamma_j} F_n(\zeta)\,\phi_j(\zeta)\,ds(\zeta), \qquad H = 2\,\mathrm{Re}[\alpha_1 F_1].
\end{equation}
We discretize the boundary integral equations by the periodic Nystr\"om method \cite{Kress:2014:LIE} (Appendix~\ref{app:bie}). Unlike Corollary~\ref{cor:section}, this requires no evaluation of the inverse maps $\Phi_j$ in the iterations, and we use Corollary~\ref{cor:section} as an independent check.

For verification, we use
\[
\varepsilon_N = \max_{i = 1, 2}\ \max_{1 \le n \le N} \frac{|\mathbb{F}^{(i)}_{1n}|}{4\pi n\gamma_L^{\,n}}, \qquad
\varepsilon_{\mathrm{ext}} = \max_{H \in \{x_1, x_2\}}\ \max_{z \in \Gamma_L} |u(1.06\,z) - H(1.06\,z)|.
\]

\begin{remark}\label{rem:check}
For the kite-shaped core of Example~\ref{ex:kite} with the test conductivities $(\sigma_0, \sigma_1, \sigma_2) = (5, 0.3, 3)$, we compare Theorem~\ref{thm:fpt}, truncated to $K \times K$ blocks, and Corollary~\ref{cor:section} with~\eqref{eq:fpt_bie} in terms of the maximal difference of $\mathbb{F}^{(i)}_{1n}/(4\pi n\gamma_2^{\,n})$ over $n \le 12$ and $i = 1, 2$. For the level-curve coatings with $(\gamma_1, \gamma_2) = (1.3, 1.6)$, both differences are $9.4\times 10^{-9}$, $6.1\times 10^{-12}$, and below $10^{-14}$ for $K = 16$, $24$, and $32$, respectively. For the coatings with
\[
\Psi_1(w) = w - \frac{0.098}{w} + \frac{0.05488}{w^2} \quad (\gamma_1 = 1.4), \qquad
\Psi_2(w) = w + \frac{0.0972}{w} + \frac{0.104976}{w^3} \quad (\gamma_2 = 1.8),
\]
the differences are
\[
\renewcommand{\arraystretch}{1.3}
\begin{array}{|c|c|c|c|c|c|}
\hline
K & 16 & 64 & 112 & 128 & 160 \\ \hline
\text{Theorem~\ref{thm:fpt}} & 7.2\times 10^{-4} & 1.3\times 10^{-6} & 6.0\times 10^{-9} & 3.1\times 10^{-6} & 1.6\times 10^{1} \\ \hline
\text{Corollary~\ref{cor:section}} & 7.2\times 10^{-4} & 1.3\times 10^{-6} & 6.0\times 10^{-9} & 1.1\times 10^{-9} & 3.5\times 10^{-11} \\ \hline
\end{array}
\]
The differences for Corollary~\ref{cor:section} decrease roughly like $0.89^K$, and the condition numbers of its truncated systems stay below $19$. The two methods agree up to $K = 112$. The largest entry of the truncated $Q$, however, grows from $1.8\times 10^{18}$ at $K = 64$ to $7.5\times 10^{52}$ at $K = 160$, and the truncated formula of Theorem~\ref{thm:fpt} loses its accuracy beyond $K = 112$.
\end{remark}

\subsection{Numerical examples}

\begin{figure}[htbp]
\centering
\includegraphics[width=\textwidth]{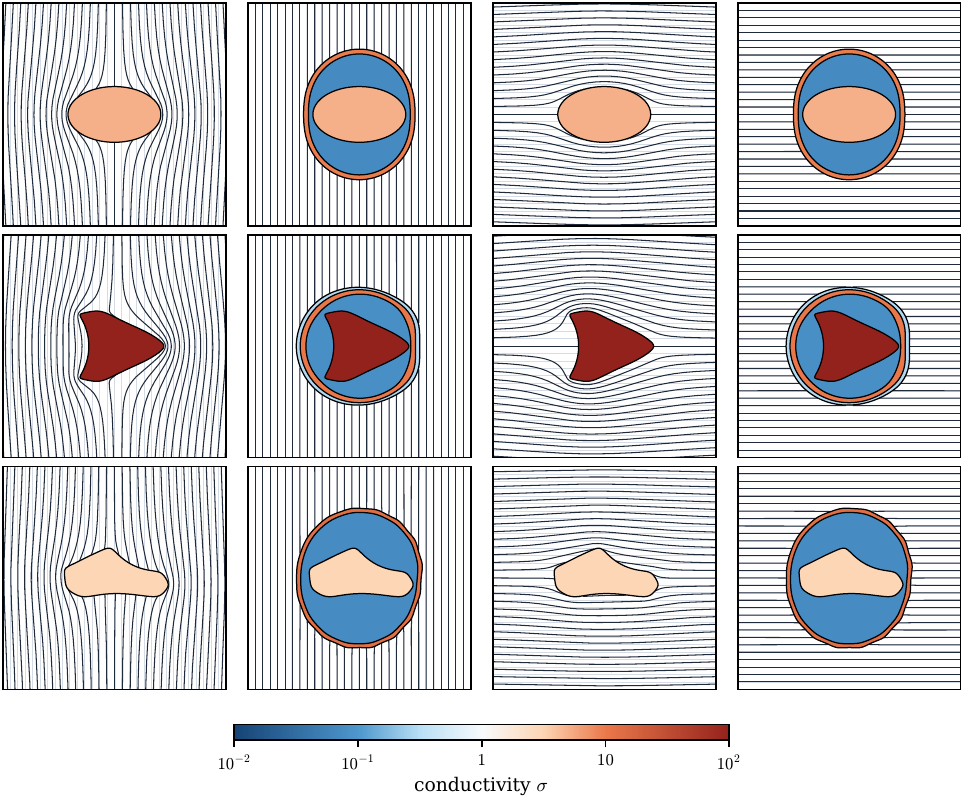}
\caption{Level curves of $u$ (black) and $H$ (gray) on $[-3, 3]^2$ outside the inclusions for the uncoated cores (first and third columns) and the coated inclusions (second and fourth columns), with $H(x) = x_1$ (first and second columns) and $H(x) = x_2$ (third and fourth columns). The rows show the elliptical core with two coatings, the kite-shaped core with three coatings, and the car-shaped core with two coatings, where the coated inclusions are neutral of order $16$ with $\gamma_L = 1.65$, $1.65$, and $1.8$, respectively.}
\label{fig:equip}
\end{figure}

We take $N = 16$ and $\gamma_L = 1.65$, except $\gamma_L = 1.8$ in Example~\ref{ex:asym} (Fig.~\ref{fig:equip}). For each core below, the zeros of $\Psi'$ lie in $|w| < 1$ and $\Psi(\{|w| = 1\})$ is a Jordan curve, so that $\Psi$ is univalent in $|w| > 1$.

In all cases, $\varepsilon_N \le 5.7\times 10^{-12}$. The remaining perturbation $\varepsilon_{\mathrm{ext}}$ comes from the entries $\mathbb{F}^{(i)}_{1n}$ with $n > N$, which are not controlled. Near $\Gamma_L$, their contributions decay only like $(\gamma_L/|\Phi|)^n$, and in each example the largest scaled entry with $N < n \le N+4$ is within a factor of five of $\varepsilon_{\mathrm{ext}}$.

\begin{example}[Elliptical core]\label{ex:ellipse}\rm
Let $\Psi(w) = w + 0.25\,w^{-1}$ and $\sigma_0 = 5$. The resulting double-coated inclusion has
\[
(\gamma_1, \sigma_1, \sigma_2) = (1.5197, 0.0714, 9.4845), \qquad \varepsilon_{\mathrm{ext}} = 9.7\times 10^{-5},
\]
while the uncoated core gives $\varepsilon_{\mathrm{ext}} = 5.3\times 10^{-1}$. Figure~\ref{fig:geometry} shows the inclusion obtained for $\gamma_2 = 2.6$. For $\gamma_2 = 2$, the solutions obtained by increasing $N$ (Appendix~\ref{app:cont}) are given by
\[
\renewcommand{\arraystretch}{1.3}
\begin{array}{|c|c|c|c|c|}
\hline
N & \gamma_1 & \sigma_1 & \sigma_2 & \varepsilon_{\mathrm{ext}} \\ \hline
8 & 1.69943 & 0.14524 & 4.2274 & 5.1\times 10^{-3} \\ \hline
16 & 1.70068 & 0.14452 & 4.2605 & 8.6\times 10^{-5} \\ \hline
24 & 1.70070 & 0.14451 & 4.2611 & 5.1\times 10^{-6} \\ \hline
\end{array}
\]
and the scaled coefficients $a_{j,k}\gamma_j^{-k-1}$ change by at most $6.2\times 10^{-3}$ from $N = 8$ to $N = 16$ and by at most $1.0\times 10^{-4}$ from $N = 16$ to $N = 24$.
If such a sequence converges to a multi-coated inclusion as $N \to \infty$, then the limit is exactly neutral by Proposition~\ref{prop:limit}. Since the solutions form families, this convergence depends on the continuation path.
\end{example}

\begin{example}[Kite-shaped core]\label{ex:kite}\rm
Let
\[
\Psi(w) = w + \frac{0.1}{w} + \frac{0.25}{w^2} - \frac{0.05}{w^3} + \frac{0.05}{w^4} - \frac{0.04}{w^5} + \frac{0.02}{w^6}
\]
and $\sigma_0 = 100$. We use three coatings and start from the neutral concentric coated disk with
\[
(\gamma_1, \gamma_2, \gamma_3) = (1.6,\ 2.0,\ 2.4), \qquad (\sigma_1, \sigma_2) = (0.08,\ 10),
\]
and decrease $\gamma_3$ as in Appendix~\ref{app:cont}. The resulting inclusion has
\[
(\gamma_1, \gamma_2) = (1.4149,\ 1.5565), \qquad (\sigma_1, \sigma_2, \sigma_3) = (0.0794,\ 10.1142,\ 0.2915),
\]
and $\varepsilon_{\mathrm{ext}} = 1.7\times 10^{-4}$, compared with $7.7\times 10^{-1}$ for the uncoated core. The finite section in Corollary~\ref{cor:section} with $K = 96$ agrees with~\eqref{eq:fpt_bie} up to $7.9\times 10^{-10}$. With two coatings, the same construction gives $\varepsilon_{\mathrm{ext}} = 5.3\times 10^{-3}$ for this core.
\end{example}

\begin{example}[Car-shaped core]\label{ex:asym}\rm
Let
\[
\Psi(w) = w + \frac{0.41 - 0.08i}{w} + \frac{0.05 - 0.1i}{w^2} + \frac{0.01i}{w^3} + \frac{-0.01 + 0.07i}{w^4} - \frac{0.02}{w^5} - \frac{0.02i}{w^6} - \frac{0.01i}{w^7} + \frac{0.01}{w^8}
\]
and $\sigma_0 = 3$. This core has no symmetry, and we take complex $a_{j,k}$. The continuation in $\gamma_2$ stagnates below $\gamma_2 = 1.75$ as $\Gamma_1$ approaches $\Gamma_2$, and we stop at $\gamma_2 = 1.8$. We do not know whether solutions exist below this range. The resulting double-coated inclusion has
\[
(\gamma_1, \sigma_1, \sigma_2) = (1.6859, 0.0742, 12.6741), \qquad \varepsilon_{\mathrm{ext}} = 5.4\times 10^{-3},
\]
compared with $3.4\times 10^{-1}$ for the uncoated core. The finite section in Corollary~\ref{cor:section} with $K = 96$ agrees with~\eqref{eq:fpt_bie} up to $1.7\times 10^{-11}$. The perturbation is larger than in Examples~\ref{ex:ellipse} and~\ref{ex:kite} because the scaled entries with $16 < n \le 20$ are as large as $2.5\times 10^{-2}$.
\end{example}

\section{Conclusion}
\label{sec:conclusion}

We expressed the FPTs of a multi-coated inclusion with arbitrary analytic interfaces by transfer matrices built from the Faber polynomials and the exterior conformal mappings of the interfaces. Since this expression involves continuation from each interface to the next inner one, its truncations are unstable for general coatings. The coupled formulation over all interfaces avoids this continuation. It is uniquely solvable for every multi-coated inclusion, and its finite sections converge geometrically.

Using the implicit function theorem near a neutral coated disk, we proved that every core with analytic boundary and positive conductivity admits double coatings neutral of arbitrary order $N$ when the coatings are sufficiently large. For an elliptical core, a kite-shaped core, and a car-shaped core without symmetry, we numerically obtained coatings of moderate size that are neutral of order $16$. They reduce the exterior field perturbation by three to four orders of magnitude for the first two cores and by about two orders for the third.

Two questions remain. The first is whether a prescribed core of general shape admits exactly neutral coatings with finitely many isotropic layers. For the elliptical core, the coatings obtained along our continuation appear to converge as $N$ increases, and Proposition~\ref{prop:limit} would then give an exactly neutral limit. Proving such convergence requires a choice of solution within the family of solutions of~\eqref{fx:condition}. This family could also be used to reduce the entries beyond the order $N$, which dominate the remaining perturbation in Example~\ref{ex:asym}. The second is to extend the approach to three dimensions, where the conformal mappings are no longer available.

\begin{appendices}
\section{Coefficient bounds}\label{sec:bounds}

\begin{lemma}\label{lem:compact}
Let $\kappa > 0$ be such that every $\Psi_j$ is conformal in $|w| > \gamma_j - \kappa$, and $q_0 = \max_j(\gamma_j - \kappa)/\gamma_j$. Then $U_j$ and $K_j$ ($1 \le j \le L+1$) are unit upper triangular with
\[
U_j = K_j^{-1}.
\]
For every $q \in (q_0, 1)$ sufficiently close to $1$, there exists $c > 0$ such that
\begin{align*}
|(C_j)_{kn}| &\le c\, q^{k+n}\gamma_j^{\,k+n} && (0 \le j \le L,\ k, n \ge 1), \\
|(U_j)_{kn}| &\le c\, q^{k+n}\gamma_{j-1}^{-k}\gamma_j^{\,n} && (1 \le j \le L,\ k, n \ge 1), \\
|(M_{j+1})_{kn}| &\le c\, q^{k+n}\gamma_{j+1}^{\,k}\gamma_j^{-n} && (0 \le j < L,\ k, n \ge 0), \\
|(N_{j+1})_{kn}| &\le c\, q^{k+n}\gamma_{j+1}^{\,k}\gamma_j^{\,n} && (0 \le j < L,\ k \ge 0,\ n \ge 1).
\end{align*}
Moreover, for each $m \ge 1$, there exists $c_m > 0$ such that the Laurent coefficients of $F_m \circ \Psi_L$ on $|w| = \gamma_L$ satisfy
\[
|(F_m^+)_n| \le c_m q^n \gamma_L^{-n} \quad (n \ge 0), \qquad |(F_m^-)_n| \le c_m q^n \gamma_L^{\,n} \quad (n \ge 1).
\]
\end{lemma}

\begin{proof}
Since $\Phi_j(\Psi_{j-1}(w)) = w + O(1)$, $K_j$ and $U_j$ are unit upper triangular. Substituting $w = \Phi_{j-1}(\Psi_j(t))$ into~\eqref{eq:MNK} gives
\[
t^{-n} = \sum_{k \ge n} (K_j)_{nk} \sum_{l \ge k} (U_j)_{kl}\, t^{-l}
\]
with finitely many terms for each power of $t$. Hence $K_j U_j = I$.

We now prove the bounds, starting with the Grunsky coefficients. For $r \in (\gamma_j - \kappa, \gamma_j)$, the function
\[
\log\frac{\Psi_j(w) - \Psi_j(\tau)}{w - \tau} = -\sum_{k, n \ge 1} \frac{(C_j)_{kn}}{k}\, w^{-k}\tau^{-n}
\]
is holomorphic in $\{|w| \ge r\} \times \{|\tau| \ge r\}$ by the univalence of $\Psi_j$ \cite{Duren:1983:UF,Pommerenke:1975:UF}, and Cauchy's estimate yields $|(C_j)_{kn}| \le c\, k\, r^{k+n}$.

To estimate $U_j$ for $1 \le j \le L$, we choose $r \in (\gamma_j - \kappa, \gamma_j)$ such that $\Psi_j(\{|w| = r\})$ encloses $\Gamma_{j-1}$. Then $h = \Phi_{j-1} \circ \Psi_j$ is holomorphic in $\{|w| \ge r\}$,
\[
s = \min_{|w| = r} |h(w)| > \gamma_{j-1},
\]
and
\[
|(U_j)_{kn}| = \Big|\frac{1}{2\pi i}\int_{|w| = r} h(w)^{-k}\, w^{n-1}\,dw\Big| \le r^n s^{-k}.
\]

It remains to estimate $M_{j+1}$ and $N_{j+1}$ for $0 \le j < L$. We choose $R \in (\gamma_{j+1} - \kappa, \gamma_{j+1})$ and $\gamma_j - \kappa < r_1 < \gamma_j < r_2$ such that
\[
A = \Psi_j(\{r_1 \le |w| \le r_2\}) \ \text{ lies inside } \ \Psi_{j+1}(\{|\tau| = R\}).
\]
For $z \in A$, $\tau \mapsto \tau\Psi_{j+1}'(\tau)/(\Psi_{j+1}(\tau) - z)$ is holomorphic in $|\tau| \ge R$, and~\eqref{eq:faber} gives
\[
F_k^{j+1}(z) = \frac{1}{2\pi i}\int_{|\tau| = R} \frac{\tau^k\, \Psi_{j+1}'(\tau)}{\Psi_{j+1}(\tau) - z}\,d\tau,
\qquad \text{hence} \quad |F_k^{j+1}(z)| \le c\, R^k \quad (k \ge 0).
\]
The Laurent coefficients of $F_k^{j+1} \circ \Psi_j$ on $r_1 < |w| < r_2$ then satisfy
\[
|(M_{j+1})_{kn}| \le c\, R^k r_2^{-n} \quad (n \ge 0), \qquad |(N_{j+1})_{kn}| \le c\, R^k r_1^{\,n} \quad (n \ge 1).
\]

Finally, fix $m \ge 1$. Since $F_m \circ \Psi_L$ is holomorphic in $|w| > \gamma_L - \kappa$ with a pole of order $m$ at $\infty$, we have $(F_m^+)_n = 0$ for $n > m$, which gives the bound for $F_m^+$. For $r_L \in (\gamma_L - \kappa, \gamma_L)$ and $n \ge 1$,
\[
(F_m^-)_n = \frac{1}{2\pi i}\int_{|w| = r_L} F_m\big(\Psi_L(w)\big)\,w^{n-1}\,dw,
\qquad \text{hence} \quad |(F_m^-)_n| \le c_m r_L^{\,n}.
\]
Since every ratio below is less than $1$, the bounds hold for every $q < 1$ with
\[
q > \max\Big\{\max_j\Big(\frac{r}{\gamma_j},\ \frac{\gamma_{j-1}}{s},\ \frac{R}{\gamma_{j+1}},\ \frac{\gamma_j}{r_2},\ \frac{r_1}{\gamma_j}\Big),\ \frac{r_L}{\gamma_L}\Big\}. \qedhere
\]
\end{proof}

\section{Numerical methods}\label{app:num}

All computations are performed in Python with NumPy.

\subsection{Boundary integral equation}\label{app:bie}

For $x \in \Gamma_i$, $0 \le i \le L$, the densities in~\eqref{eq:fpt_bie} satisfy \cite{Ammari:2007:PMT}
\[
\lambda_i\,\phi_i(x) - \frac{1}{2\pi}\sum_{j=0}^{L}\int_{\Gamma_j}\frac{\langle x - y, \nu_x\rangle}{|x - y|^2}\,\phi_j(y)\,ds(y) = \frac{\partial H}{\partial \nu_x}(x),
\]
where $\nu_x$ is the outward unit normal to $\Gamma_i$ at $x$. For $j = i$, the function $\langle x - y, \nu_x\rangle/|x - y|^2$ extends analytically to $y = x$ with the value $\frac{1}{2}$ times the signed curvature of $\Gamma_i$ at $x$. With $t_p = 2\pi p/n_{\mathrm{q}}$ and
\[
x_{j,p} = \Psi_j\big(\gamma_j e^{it_p}\big), \qquad
\omega_{j,p} = \frac{2\pi\gamma_j}{n_{\mathrm{q}}}\,\big|\Psi_j'\big(\gamma_j e^{it_p}\big)\big|, \qquad 0 \le p < n_{\mathrm{q}},
\]
we replace each integral by the trapezoidal rule
\[
\int_{\Gamma_j} g\,ds \approx \sum_{p=0}^{n_{\mathrm{q}}-1} g(x_{j,p})\,\omega_{j,p},
\]
which converges exponentially for analytic periodic integrands \cite{Kress:2014:LIE}, and collocate at $x_{i,p}$. We use $n_{\mathrm{q}} = 256$ in the iterations, $384$ in the continuation in $N$, $512$ in the final iterations, $1024$ for $\varepsilon_N$ and $\varepsilon_{\mathrm{ext}}$, and $1536$ for the reference values in Remark~\ref{rem:check}.

Since $F_1(z) = z - a_0$, the fields $H = x_1$ and $H = x_2$ correspond to $\alpha_1 = \frac{1}{2}$ and $\alpha_1 = -\frac{i}{2}$ up to constants. For their densities $\phi_j^{(1)}, \phi_j^{(2)}$, let
\[
\mathcal{I}^{(1)}_n = \sum_{j=0}^{L}\sum_{p=0}^{n_{\mathrm{q}}-1} F_n(x_{j,p})\,\phi^{(1)}_j(x_{j,p})\,\omega_{j,p}, \qquad
\mathcal{I}^{(2)}_n = \sum_{j=0}^{L}\sum_{p=0}^{n_{\mathrm{q}}-1} F_n(x_{j,p})\,\phi^{(2)}_j(x_{j,p})\,\omega_{j,p}.
\]
By~\eqref{eq:fpt_bie},
\[
\mathbb{F}^{(1)}_{1n} = \mathcal{I}^{(1)}_n + i\,\mathcal{I}^{(2)}_n, \qquad \mathbb{F}^{(2)}_{1n} = \mathcal{I}^{(1)}_n - i\,\mathcal{I}^{(2)}_n.
\]
For $\Psi(w) = w + a_0 + \sum_{k \ge 1} a_k w^{-k}$, the Faber polynomials are evaluated by the recursion \cite{Duren:1983:UF}
\[
F_0 = 1, \qquad F_{m+1}(z) = (z - a_0)F_m(z) - \sum_{k=1}^{m} a_k F_{m-k}(z) - m\,a_m, \qquad m \ge 0.
\]
The exterior field $u - H = \sum_{j} \mathcal{S}_{\Gamma_j}[\phi_j]$ is evaluated at
\[
z_p = 1.06\,\Psi_L\big(\gamma_L e^{2\pi i p/720}\big), \qquad 0 \le p < 720,
\]
by the trapezoidal rule after trigonometric interpolation of $x_{j,p}$, $\omega_{j,p}$, and $\phi_j(x_{j,p})$ to $4n_{\mathrm{q}}$ nodes. For the uncoated core, we solve the same equation with $\Gamma_0$ only, $\sigma_0$, and background conductivity $1$, and evaluate at the same points.

\subsection{Nonlinear solver}\label{app:solver}

The Jacobian $\boldsymbol{J}$ of $\boldsymbol{f}$ is computed by forward differences,
\[
\boldsymbol{J}\boldsymbol{e}_l = \frac{\boldsymbol{f}\big(\boldsymbol{x} + 10^{-7}\max(1, |x_l|)\,\boldsymbol{e}_l\big) - \boldsymbol{f}(\boldsymbol{x})}{10^{-7}\max(1, |x_l|)}.
\]
At each iteration, we try
\[
\Delta_{\mathrm{LM}} = -\Big(\boldsymbol{J}^T\boldsymbol{J} + \mu\, \big(d_l\,\delta_{lm}\big)_{l,m}\Big)^{-1}\boldsymbol{J}^T\boldsymbol{f}(\boldsymbol{x}), \qquad
\Delta_{\mathrm{GN}} = -\boldsymbol{J}^\dagger\boldsymbol{f}(\boldsymbol{x}) \quad (\mu < 10^{-6}),
\]
where $d_l = 1$ for the radii and logarithmic conductivities, $d_l = 1 + n^2$ for the real and imaginary parts of the scaled coefficients $a_{j,n}$, and the pseudo-inverse $\boldsymbol{J}^\dagger$ discards the singular values below $10^{-12}$ times the largest one. A candidate $\boldsymbol{x} + \Delta$ is accepted if it is admissible and
\[
\|\boldsymbol{f}(\boldsymbol{x} + \Delta)\|_2 < \|\boldsymbol{f}(\boldsymbol{x})\|_2.
\]
The candidates are tried in the order $\Delta_{\mathrm{LM}}, \Delta_{\mathrm{GN}}$, and the first accepted one is taken. Starting from $\mu = 10^{-4}$, we set
\[
\mu \leftarrow \max\big(0.3\,\mu,\ 10^{-14}\big) \ \text{ after acceptance}, \qquad \mu \leftarrow 5\,\mu \ \text{ after rejection},
\]
with at most $14$ rejections per iteration and at most $60$ iterations ($80$ in the continuation in $N$). We stop when $\|\boldsymbol{f}(\boldsymbol{x})\|_2 < 10^{-13}$ or no candidate is accepted.

A vector $\boldsymbol{x}$ is admissible if
\[
|\ln\sigma_j| \le 12, \qquad |\sigma_j - \sigma_{j+1}| \ge 10^{-6}, \qquad 1 < \gamma_1 < \dots < \gamma_L,
\]
and the points $z_{j,p} = \Psi_j(\gamma_j e^{2\pi i p/384})$, $0 \le p < 384$, $0 \le j \le L$, satisfy
\[
\min_{p}\big|\Psi_j'\big(\gamma_j e^{2\pi i p/384}\big)\big| \ge 0.1, \qquad
\min_{p,q}|z_{j-1,p} - z_{j,q}| \ge 0.03, \qquad 1 \le j \le L.
\]
Moreover, no two non-adjacent edges of the polygon through $z_{j,0}, \dots, z_{j,383}$ intersect, and for $j \ge 1$ this polygon has winding number $1$ about every $z_{j-1,16p}$.

\subsection{Continuation}\label{app:cont}

For concentric disks, let $\sigma^{\mathrm{eff}}_0 = \sigma_0$ and
\[
\sigma^{\mathrm{eff}}_j = \sigma_j\,\frac{(\sigma^{\mathrm{eff}}_{j-1} + \sigma_j) + r_j(\sigma^{\mathrm{eff}}_{j-1} - \sigma_j)}{(\sigma^{\mathrm{eff}}_{j-1} + \sigma_j) - r_j(\sigma^{\mathrm{eff}}_{j-1} - \sigma_j)}, \qquad r_j = \Big(\frac{\gamma_{j-1}}{\gamma_j}\Big)^2, \qquad 1 \le j \le L.
\]
The coated disk is neutral if $\sigma^{\mathrm{eff}}_L = 1$ \cite{Hashin:1962:EMH}. Given $\sigma_1, \dots, \sigma_{L-1}$, we take $\sigma_L$ as the positive root of
\[
(1 - r_L)\,\sigma_L^2 + (\sigma^{\mathrm{eff}}_{L-1} - 1)(1 + r_L)\,\sigma_L - \sigma^{\mathrm{eff}}_{L-1}(1 - r_L) = 0,
\]
with $a_{j,k} = 0$ and $\gamma_L = 2.4$. For $L = 2$, we take $\gamma_1 = 1.7$ and $\sigma_1 = 0.2$. For $L = 3$, we use the values in Example~\ref{ex:kite}.

We then replace $a_k$ by $t\,a_k$ with $t = l/n_s$, $l = 1, \dots, n_s$, where $n_s = 5$, $12$, and $8$ for the cores in Examples~\ref{ex:ellipse},~\ref{ex:kite}, and~\ref{ex:asym}, respectively. For $L = 2$, we decrease $\gamma_2$ by $0.05$ down to $1.65$ ($1.8$ in Example~\ref{ex:asym}) and set $\gamma_1 \leftarrow \min(\gamma_1, \gamma_2 - 0.05)$ before each solve. For Fig.~\ref{fig:geometry}, we instead increase $\gamma_2$ to $2.6$ in steps of $0.1$. For $L = 3$, we decrease $\gamma_3$ to $\gamma_3'$ with step $0.05$ initially and first try
\[
\gamma_j - 1 \leftarrow (\gamma_j - 1)\,\frac{\gamma_3' - 1}{\gamma_3 - 1}, \qquad j = 1, 2,
\]
then the unchanged $\gamma_1, \gamma_2$, and accept the step if $\|\boldsymbol{f}\|_2 < 10^{-11}$. Otherwise, we halve the step.

Finally, we increase $N$ by $4$ up to $16$ ($24$ in Example~\ref{ex:ellipse}) with $a_{j,k} = 0$ for the new $k$, and solve once more with $n_{\mathrm{q}} = 512$.

\subsection{Transfer matrices and finite sections}

The entries of $M_j, N_j, C_j$ are the Laurent coefficients of $F_m^j \circ \Psi_{j-1}$ and $F_m^j \circ \Psi_j$, computed by the FFT on $|w| = \gamma_{j-1}$ and $|w| = \gamma_j$ with $4096$ points. For $1 \le j \le L$, $\Phi_j \circ \Psi_{j-1}$ need not be defined on $|w| = \gamma_{j-1}$. We therefore compute the $K \times K$ section of $U_j$ from~\eqref{eq:U} on $|w| = \gamma_j$, where $\Phi_{j-1} \circ \Psi_j$ is defined, and take its inverse as the $K \times K$ section of $K_j$, which is exact since $U_j$ is upper triangular and $K_j = U_j^{-1}$ (Lemma~\ref{lem:compact}). For $j = L+1$, $\Phi \circ \Psi_L$ is defined on $|w| = \gamma_L$, and we compute $K_{L+1}$ there directly. We evaluate $\Phi_j(z)$ by the Newton iteration
\[
w \leftarrow w - \frac{\Psi_j(w) - z}{\Psi_j'(w)}, \qquad w = z \ \text{initially},
\]
stopped when the update is below $10^{-15}|w|$. In Theorem~\ref{thm:fpt}, let
\[
D_j = \begin{bmatrix}
\gamma_j^{\mathbb{N}} & 0 & 0 & 0 \\
0 & \gamma_j^{-\mathbb{N}} & 0 & 0 \\
0 & 0 & \gamma_j^{\mathbb{N}} & 0 \\
0 & 0 & 0 & \gamma_j^{-\mathbb{N}}
\end{bmatrix}, \qquad 0 \le j \le L, \qquad D_{L+1} = D_0.
\]
Inserting $D_j^{-1}D_j$ between adjacent factors of $Q$, we replace
\[
T_j \to D_j T_j D_j^{-1}, \qquad B_j \to D_{j-1} B_j D_j^{-1} \quad (1 \le j \le L+1), \qquad B_0 \to D_0 B_0 D_0^{-1}.
\]
This removes the factors $\gamma_j^{\pm 2\mathbb{N}}$ from $T_j$, turns the entries of $B_j$ into
\[
(M_j)_{mk}\,\gamma_{j-1}^{\,k}\gamma_j^{-m}, \qquad (N_j)_{mk}\,\gamma_{j-1}^{-k}\gamma_j^{-m}, \qquad (K_j)_{nk}\,\gamma_{j-1}^{-k}\gamma_j^{\,n}, \qquad (C_j)_{mn}\,\gamma_j^{-m-n},
\]
with $\gamma_{L+1} = \gamma_0$, and replaces $Q$ by $D_0QD_0^{-1} = Q$ since $\gamma_0 = 1$.

In Corollary~\ref{cor:section}, the equations are the Laurent modes $-K \le k \le K$ on $|w| = \gamma_j$, computed by the FFT with $\max(1024, 8K)$ points, and the unknowns are
\[
\theta_{j,k}\gamma_j^{\,k}, \qquad \vartheta_{j,k}\gamma_j^{\,k}, \qquad \xi_{j,k}\gamma_j^{-k}, \qquad \eta_{j,k}\gamma_j^{-k}.
\]
Since $\mathcal{A}$ is real-linear, we solve for the real and imaginary parts, a real system of size $4(2K+1)(L+1)$, whose condition number is the one in Remark~\ref{rem:check}. By~\eqref{eq:U}, the coefficient of $w^{-n}$ in
\[
\sum_{k=1}^{K}\xi_{L,k}\big(\Phi_L(\Psi(w))\big)^{-k}, \qquad |w| = 1.5\rho_L,
\]
equals $\sum_{k=1}^{n}\xi_{L,k}(U_{L+1})_{kn}$ for $1 \le n \le K$. We compute it by the FFT with $4096$ points and obtain $\mathbb{F}^{(1)}_{1n}$ from Theorem~\ref{thm:wellposed}, and $\mathbb{F}^{(2)}_{1n}$ likewise from $\eta_L$.

\section{Proof of Theorem~\ref{thm:exist}}\label{app:exist}

Since $\Phi(z) = z - a_0 + O(|z|^{-1})$,~\eqref{eq:fptdef} shows that $\Omega$ is neutral of order $N$ if and only if $u - H = O(|z|^{-N-1})$ for every $H(z) = 2\,\mathrm{Re}[\alpha_1 z]$. This condition is invariant under translation and dilation, so we may assume $z_0 = 0$ and replace $D$ by $\delta D$ with $\delta = R^{-1}$, enclosed by $\Gamma_j = \Psi_j(\{|w| = \gamma_j\})$ with
\begin{equation}\label{eq:psi_scaled}
\Psi_1(w) = w + \sum_{k=1}^{N} a_{1,k}\,w^{-k}, \qquad \Psi_2(w) = w + \sum_{k=0}^{N-2} a_{2,k}\,w^{-k}.
\end{equation}
For such an inclusion and $H(z) = 2\,\mathrm{Re}[\alpha_1 z]$, we write
\begin{equation}\label{eq:e_exp}
u(z) - H(z) = 2\,\mathrm{Re}\Big[\sum_{n \ge 1}\big(\alpha_1 e^{(1)}_n + \overline{\alpha_1}\,e^{(2)}_n\big) z^{-n}\Big], \qquad |z| > \max_{\Gamma_2}|z|.
\end{equation}

By~\eqref{eq:fptdef}, $\mathbb{F}^{(2)}_{11} = -4\pi e^{(2)}_1$, so $e^{(2)}_1$ is real by~\eqref{eq:real}. The inclusion is therefore neutral of order $N$ if and only if $\mathcal{F}(\delta, \boldsymbol{y}) = 0$, where
\[
\boldsymbol{y} = \Big(\sigma_2,\ (a_{1,k})_{k=1}^{N},\ (a_{2,k})_{k=0}^{N-2}\Big), \qquad
\mathcal{F}(\delta, \boldsymbol{y}) = \Big(e^{(2)}_1,\ (e^{(1)}_n)_{n=1}^{N},\ (e^{(2)}_n)_{n=2}^{N}\Big),
\]
both in $\mathbb{R} \times \mathbb{C}^N \times \mathbb{C}^{N-1} \cong \mathbb{R}^{4N-1}$. Let $\boldsymbol{y}^* = (\sigma_2^*, 0, 0)$. Since $p(\sigma_2)$, the left-hand side of~\eqref{eq:neutral_disk_root}, satisfies
\[
p(0) = -\sigma_1(1 - r) < 0, \qquad p(1) = 2r(\sigma_1 - 1) \neq 0, \qquad p(\sigma_1) = 2\sigma_1(\sigma_1 - 1) \neq 0,
\]
the root $\sigma_2^*$ is unique and $\sigma_2^* \notin \{1, \sigma_1\}$. With $\lambda_1^* = \frac{\sigma_1 + \sigma_2^*}{2(\sigma_1 - \sigma_2^*)}$ and $\lambda_2^* = \frac{\sigma_2^* + 1}{2(\sigma_2^* - 1)}$, it satisfies
\begin{equation}\label{eq:neutral_lam}
\lambda_1^*\gamma_2^2 + \lambda_2^*\gamma_1^2 = 0.
\end{equation}
Since $|\lambda_1^*| > \frac{1}{2}$ and $\gamma_1 < \gamma_2$,
\begin{equation}\label{eq:dm_neg}
4\lambda_1^*\lambda_2^* + \Big(\frac{\gamma_1}{\gamma_2}\Big)^{2m} = -4(\lambda_1^*)^2\Big(\frac{\gamma_2}{\gamma_1}\Big)^2 + \Big(\frac{\gamma_1}{\gamma_2}\Big)^{2m} < 0, \qquad m \ge 1.
\end{equation}
Fix $\kappa \in (0, \gamma_1/2)$, and let $V$ be a neighborhood of $\boldsymbol{y}^*$ in which $\sigma_2 \in (0, \infty) \setminus \{1, \sigma_1\}$ and
\[
\sum_{k=1}^{N} k|a_{1,k}|(\gamma_1 - \kappa)^{-k-1} < 1, \qquad \sum_{k=1}^{N-2} k|a_{2,k}|(\gamma_2 - \kappa)^{-k-1} < 1.
\]
Then $\Psi_1, \Psi_2$ are univalent in $|w| > \gamma_j - \kappa$, and, after shrinking $V$, $\Gamma_1 \Subset \Gamma_2$ enclose a fixed disk $\{|z| < \rho_0\}$.

The real-analytic dependence of the solution on the size of a small inclusion is well known \cite{DallaRiva:2021:SPB}. We need it jointly with the parameters $\boldsymbol{y}$ of the coatings.

\begin{lemma}\label{lem:analytic}
After shrinking $V$, there exists $\delta_1 > 0$ such that $\mathcal{F}$ extends real-analytically to $(-\delta_1, \delta_1) \times V$. At $\delta = 0$, $\mathcal{F}(0, \boldsymbol{y})$ is given by~\eqref{eq:e_exp} for the inclusion without core, with interfaces $\Gamma_1, \Gamma_2$ and conductivities $\sigma_1, \sigma_2, 1$.
\end{lemma}

\begin{proof}
We use the boundary integral equations of Appendix~\ref{app:num} for $u = H + \sum_{j=0}^{2}\mathcal{S}_{\Gamma_j}[\phi_j]$, with $\Gamma_0 = \delta\,\partial D$, and pull the densities back to $\mathbb{T} = \mathbb{R}/2\pi\mathbb{Z}$ by
\[
\begin{aligned}
&x_0(t) = \Psi(\gamma_0 e^{it}), &\qquad &x_j(t) = \Psi_j(\gamma_j e^{it}), \\
&\tilde{\phi}_0(t) = \phi_0\big(\delta x_0(t)\big), &\qquad &\tilde{\phi}_j(t) = \phi_j\big(x_j(t)\big), \qquad j = 1, 2,
\end{aligned}
\]
with the arc lengths $\delta\,\omega_0(t)\,dt$ on $\Gamma_0$ and $\omega_j(t)\,dt$ on $\Gamma_j$. This gives a system $\mathcal{L}(\delta, \boldsymbol{y})\tilde{\boldsymbol{\phi}} = \boldsymbol{g}(\boldsymbol{y})$ on $L^2(\mathbb{T})^3$. We write its kernels with the normal $\nu_{x_0(t)}$ of $\partial D$ and the signed weight $\delta\,\omega_0(t)$, so that they are defined for all real $\delta$ and coincide with the boundary integral equations for $\delta > 0$. Its $(0,0)$ block is $\lambda_0 I - \mathcal{K}^*_{\partial D}$ with the Neumann--Poincar\'e operator $\mathcal{K}^*_{\partial D}$, independently of $(\delta, \boldsymbol{y})$, since the kernel $\langle x - y, \nu_x\rangle|x - y|^{-2}\,ds(y)$ is invariant under dilation. The $(i,0)$ blocks, $i = 1, 2$, carry the factor $\delta$ from the arc length of $\Gamma_0$ and vanish at $\delta = 0$. The other blocks have kernels that are real-analytic in $(\delta, \boldsymbol{y})$, since $|\delta x_0(t) - x_j(s)| \ge \rho_0/2$ for $|\delta| < \delta_1$. The right-hand side $\boldsymbol{g}(\boldsymbol{y})$ consists of $\partial_\nu H$ at $\delta x_0(t)$ and $x_j(t)$, and is independent of $\delta$ since $\nabla H$ is constant.

At $(0, \boldsymbol{y}^*)$, $\mathcal{L}$ is block upper triangular with the diagonal blocks $\lambda_0 I - \mathcal{K}^*_{\partial D}$ and the operator of the concentric circles $|z| = \gamma_1, \gamma_2$ with conductivities $\sigma_1, \sigma_2^*, 1$, which are invertible \cite{Ammari:2007:PMT}. Hence $\tilde{\boldsymbol{\phi}} = \mathcal{L}^{-1}\boldsymbol{g}$ is real-analytic near $(0, \boldsymbol{y}^*)$. Expanding $\ln|z - \zeta|$ for large $|z|$ gives
\[
-4\pi n\big(\alpha_1 e^{(1)}_n + \overline{\alpha_1}\,e^{(2)}_n\big) = \delta^{n+1}\int_{\mathbb{T}} x_0^n\,\tilde{\phi}_0\,\omega_0\,dt + \sum_{j=1}^{2}\int_{\mathbb{T}} x_j^n\,\tilde{\phi}_j\,\omega_j\,dt.
\]
At $\delta = 0$, the first integral vanishes and $(\tilde{\phi}_1, \tilde{\phi}_2)$ solves the system for the inclusion without core.
\end{proof}

At $\delta = 0$, we use Lemma~\ref{lem:rep} for the inclusion without core, with $\Gamma_1, \Gamma_2$ in place of $\Gamma_0, \Gamma_1$. There are holomorphic $\varphi_j, \psi_j$, $j = 1, 2, 3$, with $\varphi_1, \psi_1$ holomorphic inside $\Gamma_1$,
\[
\varphi_3(z) = z + \sum_{n \ge 1} e^{(1)}_n z^{-n}, \qquad \psi_3(z) = \sum_{n \ge 1} e^{(2)}_n z^{-n},
\]
and
\begin{equation}\label{eq:coreless_bc}
\varphi_j = 2\lambda_j\,\varphi_{j+1} + \overline{\psi_{j+1}}, \qquad \psi_j = 2\lambda_j\,\psi_{j+1} + \overline{\varphi_{j+1}} \qquad \text{on } \Gamma_j, \quad j = 1, 2,
\end{equation}
with $\lambda_1 = \frac{\sigma_1 + \sigma_2}{2(\sigma_1 - \sigma_2)}$ and $\lambda_2 = \frac{\sigma_2 + 1}{2(\sigma_2 - 1)}$. At $\boldsymbol{y}^*$, by~\eqref{eq:neutral_lam},
\[
\varphi_3 = z, \quad \psi_3 = 0, \qquad \varphi_2 = 2\lambda_2^*z, \quad \psi_2 = \gamma_2^2 z^{-1}, \qquad \varphi_1 = \Big(4\lambda_1^*\lambda_2^* + \frac{\gamma_2^2}{\gamma_1^2}\Big)z, \quad \psi_1 = 0.
\]

\begin{lemma}\label{lem:lin}
Let $\boldsymbol{y}(\tau) = \boldsymbol{y}^* + \tau\boldsymbol{v}$ for $\boldsymbol{v} \in \mathbb{R}^{4N-1}$, where $e^{(i)}_m = e^{(i)}_m(0, \boldsymbol{y}(\tau))$ and the components $\sigma_2, a_{j,k}$ of $\boldsymbol{y}(\tau)$ are functions of $\tau$, and all derivatives below are taken at $\tau = 0$. Set $a_{1,0} = 0$, $a_{1,m} = 0$ for $m > N$, and $a_{2,m} = 0$ for $m > N - 2$. Then
\begin{align}
\Big(4\lambda_1^*\lambda_2^* + \Big(\frac{\gamma_1}{\gamma_2}\Big)^{2m}\Big)\,\frac{d e^{(1)}_{m}}{d\tau} &= \Big(\frac{\gamma_2}{\gamma_1}\Big)^2\frac{d a_{1,m}}{d\tau} - \Big(\frac{\gamma_1}{\gamma_2}\Big)^{2m}\frac{d a_{2,m}}{d\tau}, && m \ge 1, \label{eq:lin_e1}\\
\Big(4\lambda_1^*\lambda_2^* + \Big(\frac{\gamma_1}{\gamma_2}\Big)^{2}\Big)\,\frac{d e^{(2)}_{1}}{d\tau} &= -2\Big(\frac{d\lambda_1}{d\tau}\gamma_2^2 + \frac{d\lambda_2}{d\tau}\gamma_1^2\Big), && \label{eq:lin_e2_1}\\
\Big(4\lambda_1^*\lambda_2^* + \Big(\frac{\gamma_1}{\gamma_2}\Big)^{2m}\Big)\,\frac{d e^{(2)}_{m}}{d\tau} &= 2\lambda_1^*\gamma_2^2\Big(\frac{d a_{1,m-2}}{d\tau} - \frac{d a_{2,m-2}}{d\tau}\Big), && m \ge 2, \label{eq:lin_e2_m}
\end{align}
where $\lambda_j$ is evaluated at $\sigma_2(\tau)$.
\end{lemma}

\begin{proof}
Let $\Psi_{j,\tau}$ be the maps~\eqref{eq:psi_scaled} with the coefficients of $\boldsymbol{y}(\tau)$, so that
\[
\frac{\partial\Psi_{1,\tau}}{\partial\tau}(w) = \sum_{k=1}^{N}\frac{d a_{1,k}}{d\tau}\,w^{-k}, \qquad \frac{\partial\Psi_{2,\tau}}{\partial\tau}(w) = \sum_{k=0}^{N-2}\frac{d a_{2,k}}{d\tau}\,w^{-k},
\]
and let $\varphi_j, \psi_j$ correspond to $\boldsymbol{y}(\tau)$. By Lemma~\ref{lem:analytic}, the reflection in the proof of Lemma~\ref{lem:rep}, and Cauchy's integral formula, these functions are, for small $|\tau|$, holomorphic in a fixed neighborhood of the circles $\{|z| = \gamma_j\}$ on which~\eqref{eq:coreless_bc} is posed at $\tau = 0$ and real-analytic in $\tau$ there. Differentiating~\eqref{eq:coreless_bc} at $z = \Psi_{j,\tau}(w)$ gives, on $|w| = \gamma_2$,
\[
\frac{\partial\varphi_2}{\partial\tau} = 2\frac{d\lambda_2}{d\tau} w + 2\lambda_2^*\frac{\partial\varphi_3}{\partial\tau} + \overline{\frac{\partial\psi_3}{\partial\tau}}, \qquad
\frac{\partial\psi_2}{\partial\tau} = 2\lambda_2^*\frac{\partial\psi_3}{\partial\tau} + \overline{\frac{\partial\varphi_3}{\partial\tau}} + \overline{\frac{\partial\Psi_{2,\tau}}{\partial\tau}} + \gamma_2^2 w^{-2}\frac{\partial\Psi_{2,\tau}}{\partial\tau},
\]
where the terms with $\frac{\partial\Psi_{2,\tau}}{\partial\tau}$ cancel in the first equation since $\varphi_2' = 2\lambda_2^*\varphi_3'$ at $\boldsymbol{y}^*$, and, on $|w| = \gamma_1$,
\begin{align*}
\frac{\partial\varphi_1}{\partial\tau} &= 4\frac{d\lambda_1}{d\tau}\lambda_2^* w + 2\lambda_1^*\frac{\partial\varphi_2}{\partial\tau} + \overline{\frac{\partial\psi_2}{\partial\tau}} - \frac{\gamma_2^2}{\gamma_1^2}\frac{\partial\Psi_{1,\tau}}{\partial\tau} - \frac{\gamma_2^2}{\gamma_1^4}w^2\,\overline{\frac{\partial\Psi_{1,\tau}}{\partial\tau}}, \\
\frac{\partial\psi_1}{\partial\tau} &= 2\frac{d\lambda_1}{d\tau}\gamma_2^2 w^{-1} + 2\lambda_1^*\frac{\partial\psi_2}{\partial\tau} + \overline{\frac{\partial\varphi_2}{\partial\tau}} - 2\lambda_1^*\gamma_2^2 w^{-2}\frac{\partial\Psi_{1,\tau}}{\partial\tau} + 2\lambda_2^*\overline{\frac{\partial\Psi_{1,\tau}}{\partial\tau}}.
\end{align*}
Since $\overline{w} = \gamma_2^2/w$ on $|w| = \gamma_2$, the first two equations give, in $\gamma_1 < |w| < \gamma_2$,
\begin{align*}
\frac{\partial\varphi_2}{\partial\tau}(w) &= 2\frac{d\lambda_2}{d\tau} w + \sum_{m \ge 1}\overline{\frac{d e^{(2)}_{m}}{d\tau}}\,\gamma_2^{-2m}w^m + 2\lambda_2^*\sum_{m \ge 1}\frac{d e^{(1)}_{m}}{d\tau} w^{-m}, \\
\frac{\partial\psi_2}{\partial\tau}(w) &= \sum_{m \ge 1}\overline{\frac{d e^{(1)}_{m}}{d\tau}}\,\gamma_2^{-2m}w^m + \sum_{k=0}^{N-2}\overline{\frac{d a_{2,k}}{d\tau}}\,\gamma_2^{-2k}w^k + 2\lambda_2^*\sum_{m \ge 1}\frac{d e^{(2)}_{m}}{d\tau} w^{-m} + \gamma_2^2\sum_{k=0}^{N-2}\frac{d a_{2,k}}{d\tau}w^{-k-2}.
\end{align*}
On $|w| = \gamma_1$, $\overline{\frac{\partial\Psi_{1,\tau}}{\partial\tau}}$ and $w^2\,\overline{\frac{\partial\Psi_{1,\tau}}{\partial\tau}}$ contain only nonnegative powers of $w$. Since $\frac{\partial\varphi_1}{\partial\tau}, \frac{\partial\psi_1}{\partial\tau}$ are holomorphic in $|w| < \gamma_1$, the coefficients of $w^{-m}$, $m \ge 1$, on the right-hand sides vanish. Substituting the series of $\frac{\partial\varphi_2}{\partial\tau}, \frac{\partial\psi_2}{\partial\tau}$ and using $\overline{w} = \gamma_1^2/w$ yields~\eqref{eq:lin_e1}--\eqref{eq:lin_e2_m}.
\end{proof}

\begin{proof}[\textup{\textbf{Proof of Theorem~\ref{thm:exist}}}]
By Lemma~\ref{lem:analytic}, $\mathcal{F}$ is real-analytic near $(0, \boldsymbol{y}^*)$, and $\mathcal{F}(0, \boldsymbol{y}^*) = 0$ since the coated disk is neutral. We show that $D_{\boldsymbol{y}}\mathcal{F}(0, \boldsymbol{y}^*)$ is invertible, using Lemma~\ref{lem:lin} and~\eqref{eq:dm_neg}. Only $\frac{d\sigma_2}{d\tau}$ enters~\eqref{eq:lin_e2_1}, and
\[
\frac{\partial}{\partial\sigma_2}\big(\lambda_1\gamma_2^2 + \lambda_2\gamma_1^2\big)\Big|_{\sigma_2 = \sigma_2^*} = \frac{(\sigma_1 - 1)\big(\sigma_1 + (\sigma_2^*)^2\big)\gamma_2^2}{(\sigma_1 - \sigma_2^*)^2\big((\sigma_2^*)^2 - 1\big)} \neq 0
\]
by~\eqref{eq:neutral_lam}, so $\frac{d e^{(2)}_{1}}{d\tau} \in \mathbb{R}$ determines $\frac{d\sigma_2}{d\tau}$. For $N \ge 2$,~\eqref{eq:lin_e2_m} with $m = 2$ reads $\Big(4\lambda_1^*\lambda_2^* + \Big(\frac{\gamma_1}{\gamma_2}\Big)^{4}\Big)\frac{d e^{(2)}_{2}}{d\tau} = -2\lambda_1^*\gamma_2^2\frac{d a_{2,0}}{d\tau}$ and determines $\frac{d a_{2,0}}{d\tau}$. For $1 \le k \le N - 2$,~\eqref{eq:lin_e1} with $m = k$ and~\eqref{eq:lin_e2_m} with $m = k + 2$ form the system
\[
\begin{bmatrix}
(\gamma_2/\gamma_1)^2 & -(\gamma_1/\gamma_2)^{2k} \\
2\lambda_1^*\gamma_2^2 & -2\lambda_1^*\gamma_2^2
\end{bmatrix}
\begin{bmatrix}
\frac{d a_{1,k}}{d\tau} \\ \frac{d a_{2,k}}{d\tau}
\end{bmatrix}
=
\begin{bmatrix}
\Big(4\lambda_1^*\lambda_2^* + \Big(\frac{\gamma_1}{\gamma_2}\Big)^{2k}\Big)\frac{d e^{(1)}_{k}}{d\tau} \\ \Big(4\lambda_1^*\lambda_2^* + \Big(\frac{\gamma_1}{\gamma_2}\Big)^{2(k+2)}\Big)\frac{d e^{(2)}_{k+2}}{d\tau}
\end{bmatrix},
\]
whose determinant $2\lambda_1^*\gamma_2^2\big((\gamma_1/\gamma_2)^{2k} - (\gamma_2/\gamma_1)^2\big)$ is nonzero. For the remaining $m$ with $\max(1, N - 1) \le m \le N$, $\frac{d a_{2,m}}{d\tau} = 0$ and~\eqref{eq:lin_e1} determines $\frac{d a_{1,m}}{d\tau}$. Hence $D_{\boldsymbol{y}}\mathcal{F}(0, \boldsymbol{y}^*)$ is invertible.

By the real-analytic implicit function theorem, there exist $\delta_0 \in (0, \delta_1)$ and a real-analytic $\boldsymbol{y}(\delta) \in V$, $|\delta| \le \delta_0$, with $\boldsymbol{y}(0) = \boldsymbol{y}^*$ and $\mathcal{F}(\delta, \boldsymbol{y}(\delta)) = 0$. After shrinking $\delta_0$ so that $\delta\overline{D} \subset \{|z| < \rho_0\}$, the dilation by $R = \delta^{-1} \ge R_0 = \delta_0^{-1}$ maps~\eqref{eq:psi_scaled} to the maps in Theorem~\ref{thm:exist}.
\end{proof}

\end{appendices}

\section*{Disclosure on AI Use}
Claude (Anthropic) was used to assist with the proofs, the code and computations, and the text. The author takes responsibility for all content, including the correctness of the proofs and the numerical results.

\section*{Data Availability}
The code and the computed designs that support the findings of this study are openly available at \url{https://github.com/d00thejohn/neutral-coatings}.

\section*{Conflict of Interest}
The author declares no conflict of interest.

\end{document}